\documentclass[11pt,a4paper]{article}
\usepackage[margin=1in]{geometry}
\usepackage{amsmath,amssymb,amsthm}
\usepackage{enumitem}
\usepackage{microtype}
\usepackage[hidelinks]{hyperref}
\numberwithin{equation}{section}
\DeclareMathOperator*{\argmin}{arg\,min}
\newcommand{\R}{\mathbb R}
\newcommand{\ip}[2]{\langle #1,#2\rangle}
\newcommand{\norm}[1]{\left\lVert #1\right\rVert}

\newtheorem{theorem}{Theorem}[section]
\newtheorem{lemma}[theorem]{Lemma}
\newtheorem{proposition}[theorem]{Proposition}
\newtheorem{corollary}[theorem]{Corollary}
\theoremstyle{definition}
\newtheorem{definition}[theorem]{Definition}
\newtheorem{assumption}[theorem]{Assumption}
\newtheorem{example}[theorem]{Example}

\title{A Positive Answer to Glowinski's Open Question\\
for Convex Quadratic Composite Problems}
\author{Min Tao\thanks{This research was partially supported by the National Natural
Science Foundation of China (Nos.~12471289 and 12371318).}\\[5pt]
\small School of Mathematics, National Key Laboratory for Novel Software Technology\\
\small Nanjing University, Nanjing 210093, China\\
\small \href{mailto:taom@nju.edu.cn}{\texttt{taom@nju.edu.cn}}}
\date{}

\hypersetup{
  pdfauthor={Min Tao},
  pdftitle={A Positive Answer to Glowinski's Open Question for Convex Quadratic Composite Problems},
  pdfkeywords={alternating direction method of multipliers, Glowinski's open question,
               multiplier relaxation, quadratic composite optimization, global convergence}
}

\begin{document}
\maketitle
\raggedbottom

\begin{abstract}
Glowinski asked whether the convergence interval for the multiplier
step size in the alternating direction method of multipliers (ADMM)
extends from $(0,\frac{1+\sqrt{5}}{2})$ to $(0,2)$ beyond the case of a linear
objective in one block. Counterexamples rule out this extension in
general. We establish it for two-block convex problems in which only
the first block updated by ADMM must have a convex quadratic objective.
We assume that a
Karush--Kuhn--Tucker (KKT) point exists and that the second subproblem
attains its minimum for every positive penalty parameter and every
center. For any fixed penalty parameter $\beta>0$ and multiplier step
size $\gamma\in(0,2)$, the constraint
images and multipliers converge to those of a KKT point, the objective
values converge to the optimum, and the feasibility and stationarity
residuals are $o(k^{-1/2})$. The proof exploits the affine update of the first constraint image
through a finite-horizon inequality and requires no rank conditions
on the constraint matrices.
\end{abstract}



\section{Introduction}\label{sec:intro}

Since its early development by Glowinski and Marroco~\cite{GlowinskiMarrocco1975} and Gabay and Mercier~\cite{Gab76},
the alternating direction method of multipliers (ADMM) has become a
widely used splitting method for linearly constrained convex
optimization (see Boyd et al.~\cite{BoydEtAl2011}).
A longstanding question in its convergence theory concerns the
admissible range of the multiplier step size.
The convergence result for a linear objective led
Glowinski~\cite[p.~182]{Glow84} to pose the following question.
We retain his notation and reference numbering. The citation [1]
in the quotation refers to Gabay and Mercier~\cite{Gab76}.

\begin{quote}
\textbf{Glowinski's open question.}
If $G$ is linear, it has been proved by Gabay and Mercier [1] that
ALG 2 converges if
\[
    0<\rho_n=\rho<2r.
\]
The proof of this result is rather technical, and an open question
is to decide if it can be extended to the more general cases
considered here.
\end{quote}

To interpret this question in our setting, consider the two-block
separable convex optimization problem
\begin{equation}\label{eq:general-convex-model}
 \min_{x\in\R^{n_1},\,y\in\R^{n_2}}
 \{F(x)+G(y):Ax+By=c\},
\end{equation}
\noindent where $F$ and $G$ are proper lower semicontinuous convex
functions, $A\in\R^{m\times n_1}$, $B\in\R^{m\times n_2}$, and
$c\in\R^m$.
Let $r(x,y)=Ax+By-c$. For a fixed penalty parameter $\beta>0$ and
a fixed multiplier step size $\gamma>0$, the multiplier-relaxed
ADMM (see Fortin and Glowinski~\cite{FG83} and Glowinski~\cite{Glow84}) takes the form
\begin{equation}\label{ADMM-GM}
\left\{\begin{aligned}
 x^{k+1} &\in \argmin_x
 \left\{F(x)-\ip{\lambda^k}{r(x,y^k)}
                +\tfrac{\beta}{2}\norm{r(x,y^k)}^2\right\},\\
 y^{k+1} &\in \argmin_y
 \left\{G(y)-\ip{\lambda^k}{r(x^{k+1},y)}
                +\tfrac{\beta}{2}\norm{r(x^{k+1},y)}^2\right\},\\
 \lambda^{k+1}&=\lambda^k-\gamma\beta r(x^{k+1},y^{k+1}),
\end{aligned}\right.
\end{equation}
\noindent where $\lambda^k\in\R^m$ is the multiplier.
Setting $\gamma=1$ recovers the classical
ADMM (see Boyd et al.~\cite{BoydEtAl2011}, Gabay and Mercier~\cite{Gab76}, and Glowinski and Marroco~\cite{GlowinskiMarrocco1975}).

In Glowinski's notation, $\rho$ corresponds to $\gamma\beta$ and
$r$ to $\beta$. Hence the condition $0<\rho<2r$ is equivalent to
$0<\gamma<2$ in \eqref{ADMM-GM}.
Glowinski's question is therefore whether the convergence guarantee
for multiplier-relaxed ADMM throughout $(0,2)$ extends beyond
the case where either $F$ or $G$ in
\eqref{eq:general-convex-model} is linear.

We distinguish multiplier relaxation from the relaxation of
Eckstein and Bertsekas~\cite[Theorem~8]{EB92}, which fixes $\gamma=1$
and replaces $Ax^{k+1}$ by
$\alpha Ax^{k+1}+(1-\alpha)(c-By^k)$ in both the second subproblem
and the multiplier update, with
$\alpha\in(0,2)$ (see Boyd et al.~\cite[Section~3.4.3]{BoydEtAl2011}).

Recent counterexamples by Liu, Dai, and Wen~\cite{LDW26} and Tao~\cite{Tao26} have answered Glowinski's
question negatively for general convex problems, leaving open the
identification of problem classes for which the full convergence
interval $(0,2)$ remains valid.
We give a positive answer for convex quadratic composite problems.
Only the objective of the block updated first by ADMM must be
convex quadratic.

\subsection{Motivation and the Gap in Existing Results}

Numerical evidence motivates extending the convergence range of ADMM
beyond the classical interval. In numerical experiments on
linear semidefinite programming problems, Chen et al.~\cite[Section~5.1, Figure~1]{CLST21}
found that $\gamma=1.618$ generally required fewer iterations than
$\gamma=1$, while increasing $\gamma$ from $1.618$ to $1.9$ further
reduced the iteration count on more than $80\%$ of the tested instances.

\paragraph{Convergence for general convex objectives.}
The classical convergence interval is
$0<\gamma<\varphi:=(1+\sqrt{5})/2$ (see Fortin and Glowinski~\cite{FG83} and Glowinski~\cite{Glow84}).
This restriction arises from the positivity of the coefficient
$\min\{\gamma,1+\gamma-\gamma^2\}$ in the one-step Lyapunov
estimate of Chen, Sun, and Toh~\cite[Proposition~4.1, inequality~(18)]{CST17} and
Fazel et al.~\cite[Theorem~B.1(a)--(b)]{FPST13}.
Assuming the existence of a KKT point and attainment of the subproblem
minima along the trajectory,
Chen, Sun, and Toh~\cite[Theorem~4.1(a), (d)]{CST17}
proved convergence of the multipliers and objective values,
and primal--dual convergence when $A$ and $B$ have full column rank.
He and Yang~\cite{HY98} established
convergence of the constraint images and multipliers for linearly
constrained monotone variational inequalities under their Assumption~A.
%Ergodic $O(1/k)$ bounds for proximal ADMM were established in
%\cite[Theorem~2.2]{GMM20} and \cite[Theorem~9]{BBC21}
%under their respective assumptions.

Under additional rank and regularity assumptions, strong convexity
of $G$ permits step sizes beyond $\varphi$
(see Ma et al.~\cite{MaEtAl2021}).
For general convex objectives, Liu, Dai, and Wen
\cite[Theorem~2.1 and Corollary~2.3]{LDW26} recently established
convergence of the constraint images, multipliers, and objective
values for $0<\gamma\le\gamma_{\mathrm L}:=1.886882470025$
assuming the existence of a KKT point and subproblem attainment along the trajectory.
They located the upper endpoint of the uniform convergence interval
in $(\gamma_{\mathrm L},1.886882643762680)$ and constructed a
period-$48$ example at $\gamma\approx1.88695681$ with strongly
convex objectives having globally Lipschitz gradients
(Liu, Dai, and Wen~\cite[Theorem~2.2]{LDW26}).
Tao~\cite[Theorem~2.2]{Tao26} constructed periodic trajectories
for every $\gamma\in[1.9,2)$ using a fixed pair of polyhedral convex
objectives with unique subproblem minimizers.
Thus even strong convexity and smoothness do not guarantee
convergence throughout $(0,2)$.

\paragraph{Problem classes admitting $\gamma\in(0,2)$.}
Several positive results for the full interval are known when
one block has a linear objective.
For linear $F$ and the constraint $Ax=y$,
Gabay and Mercier~\cite[Theorem~3.1 and Remark~3]{Gab76}
established strong primal convergence and boundedness of the
multipliers under a coercivity condition on $A$ and a strong
monotonicity condition on the smooth component of $G$.
They also established multiplier convergence when $G$ consists
only of this smooth component.
%For linear $F$ and strongly convex $G$,
%Zhang~\cite{Zhang26} obtained an $O(1/K^2)$ ergodic rate with
%a varying penalty parameter.

For $G(y)=d_y^\top y$,
Sun, Toh, and Yang~\cite[Theorem~3.3(iii)--(iv)]{STY15}
proved primal--dual convergence under full column rank of $B$,
the initialization $B^\top\lambda^0=d_y$, and a positive-definiteness
condition for the first block.
Chen, Li, Sun, and Toh~\cite[Section~4.1]{CLST21} subsequently
removed the requirements on $B$ and $\lambda^0$, establishing
convergence of $\{x^k\}$, $\{By^k\}$, and $\{\lambda^k\}$
assuming the existence of a KKT point and either full column rank of $A$
or strong convexity of $F$.

Most closely related to this paper, Tao and Yuan
\cite{TY2018} established convergence throughout $(0,2)$
for two convex quadratic objectives assuming the existence of a KKT point and positive
definiteness of both subproblem Hessians.
Their quadratic model permits a spectral analysis of the linear
iteration. For quadratic composite problems, such as the LASSO
and constrained least-squares problems, the second update is
generally nonlinear, and the full iteration need not be affine.
Consequently, even after diagonalizing the linear part, the
nonlinear update can couple different eigenspaces.
The classical one-step Lyapunov estimate cited above also ceases
to provide a convergence guarantee at the golden ratio.
The question addressed here is whether quadraticity of just the
first objective is sufficient to retain the entire interval
$(0,2)$, despite this coupling and without assuming positive
definiteness of the first subproblem Hessian or strong convexity
of the second objective.

\subsection{Main result}

For the quadratic composite problem \eqref{eq:problem}, under
the solvability conditions of Assumption~\ref{AS1},
Theorem~\ref{thm:main} establishes convergence of the constraint
images and multipliers to those of a KKT point and convergence
of the objective values to the optimal value for any fixed
$\beta>0$ and $\gamma\in(0,2)$, any starting pair, and any choice
of subproblem minimizers.
Corollary~\ref{cor:rate} further gives an $o(k^{-1/2})$ bound on
the feasibility and stationarity residuals.

The result allows a singular first subproblem Hessian
$Q+\beta A^\top A$ and rank-deficient constraint matrices.
If both matrices have full column rank, the primal iterates
also converge.
The all-center attainment condition ensures that the limiting
images correspond to a primal solution, whereas attainment
along the trajectory alone is insufficient
(Example~\ref{ex:limit-center}).
For a polyhedral second objective, this condition follows from KKT
existence (Proposition~\ref{prop:attainment-chain} and the discussion
following it).

For the identity splitting $x=y$, both primal sequences converge
when $F$ is convex quadratic and $F+G$ attains its minimum (Corollary~\ref{cor:identity}).
The upper bound $2$ is sharp even in this setting:
$\gamma=2$ can produce a cycle with unique subproblem minimizers
(Example~\ref{ex:two}).

\subsection{Proof strategy}

In constraint space, the first image update is affine:
\[
 Ax^{k+1}=H(c-By^k+\lambda^k/\beta)
           -A(Q+\beta A^\top A)^\dagger d,
\]
where $H=\beta A(Q+\beta A^\top A)^\dagger A^\top$ is
self-adjoint and $0\preceq H\preceq I$
(Lemma~\ref{lem:first}).
The second image update is determined by a firmly nonexpansive map
(Lemma~\ref{lem:second}), which may couple the eigenspaces of $H$.
Thus the firm nonexpansiveness inequality in the full space need
not hold componentwise on the eigenspaces, as illustrated below.

\begin{example}\label{ex:coupling}
Consider
\begin{equation}\label{eq:illustration}
\begin{array}{l}
 \min_{x,y\in\R^2}\ \tfrac12x_1^2+\delta_C(y)\\[0.1cm]
 \text{s.t.}\quad x=y,\quad
 C=\{y\in\R^2:y_1\ge y_2\},
\end{array}
\end{equation}
where $\delta_C$ is the indicator of $C$.
The triple $(x^\star,y^\star,u^\star)=(0,0,0)$ is a scaled KKT point.
For $\beta=\gamma=1$ and $u^k=\lambda^k/\beta$, we have
\[
 \begin{aligned}
 x^{k+1}&=H(y^k+u^k),\qquad H=\operatorname{diag}(1/2,1),\\
 y^{k+1}&=\Pi_C(x^{k+1}-u^k),
 \end{aligned}
\]
where $\Pi_C$ denotes the Euclidean projection onto $C$.
Starting from $y^0=(3,3)$ and $u^0=(1,0)$, we obtain
$x^1=(2,3)$, $w=x^1-u^0=(1,3)$, and $p=y^1=(2,2)$.
With $v=p-w=(1,-1)$, we have
\[
 p_1v_1=2,\qquad p_2v_2=-2,\qquad \ip{p}{v}=0.
\]
Since $\Pi_C(0)=0$, the firm nonexpansiveness inequality
$\ip{p}{v}\le0$ holds in the full space, but the corresponding
componentwise inequality fails on the first eigenspace of $H$.
\end{example}

Our approach treats the difference between two second-block
outputs as a prescribed input to a linear recurrence in the
differences of constraint images and scaled multipliers.
This recurrence separates along the eigendirections of $H$,
allowing us to derive scalar input--output estimates and invoke
firm nonexpansiveness after summing over all eigenspaces.

The key step is a scalar finite-horizon estimate
(Lemma~\ref{lem:finite}) for $h\in(0,1)$, based on a shift
identity with positive coefficients $\gamma^2h(1-h)$ and
$(2-\gamma h)(1+h)(2-\gamma)$ for $\gamma\in(0,2)$.
An additional shift inequality handles $\gamma<1$, while
$h=0$ and $h=1$ require separate boundary identities.
Combining these estimates yields a finite-horizon estimate
throughout $(0,2)$, with constants independent of the starting
index and interval length (Proposition~\ref{prop:estimate}).

The separation of linear and nonlinear updates is related to
system-theoretic analyses of optimization algorithms
by Lessard, Recht, and Packard~\cite{LRP16}, Nishihara et al.~\cite{Nishihara15},
Notarnicola and Falsone~\cite{NF22}, and Liu, Dai, and Wen~\cite{LDW26}.
In particular, Notarnicola and Falsone
\cite[Section~3.3]{NF22} establish passivity of a linear subsystem
by diagonalizing an orthogonal projector, whose eigenvalues are
zero and one. Here $H$ need not be a projector, and the interior
eigenvalues $h\in(0,1)$ are determined by $Q$, $A$, and $\beta$. The scalar finite-horizon estimate establishes input-strict passivity on these eigendirections for every
$\gamma\in(0,2)$; the two endpoint eigenvalues require distinct
estimates. In contrast to the unit-circle certificate for general
convex objectives in Liu, Dai, and Wen~\cite{LDW26}, this argument uses the quadratic
structure to obtain an explicit time-domain certificate over
the full interval. The nonlinear update need not preserve any
eigenspace of $H$.

For two trajectories generated with the same $\beta$ and $\gamma$,
let $Z^k=(c-By^k,\lambda^k/\beta)$ and
$V_k=Z^k-\widetilde Z^k$.
The finite-horizon estimate yields the uniform comparison bound
(Lemma~\ref{lem:bounded})
\[
 \sup_{k\ge\ell}\norm{V_k}^2
 +\sum_{k=\ell}^{\infty}\norm{V_{k+1}-V_k}^2
 \le C\norm{V_\ell}^2,\qquad \ell\ge0,
\]
where $C>0$ depends only on $H$ and $\gamma$.
Comparison with a fixed point yields boundedness and square
summability of successive differences.
Together with continuity of the iteration map, these properties
ensure that every cluster point is a fixed point.
Restarting the comparison near a cluster point establishes
whole-sequence convergence, while comparison with the one-step
shift yields the $o(k^{-1/2})$ last-iterate residual bound.

\paragraph{Organization.}
Section~\ref{sec:prelim} states the assumptions and main theorem.
Sections~\ref{sec:images} and~\ref{sec:bound} derive the
constraint-space iteration and finite-horizon estimate.
Section~\ref{sec:convergence} establishes convergence and the
residual bound, while Section~\ref{sec:applications} discusses
applications and limitations.
Section~\ref{sec:end} concludes the paper.
Appendices~\ref{sec:scalar-proof} and~\ref{app:solvability}
provide the proof of the scalar estimate and characterize the
solvability assumptions, respectively.
\section{Preliminaries}\label{sec:prelim}

Throughout the paper, $\ip{\cdot}{\cdot}$ and $\norm{\cdot}$ denote the
Euclidean inner product and norm, respectively.
For matrices, $\norm{\cdot}$ denotes the induced Euclidean operator norm.
We write $\mathbb N_0=\{0,1,\ldots\}$ and denote
by $\mathbb S_+^n$ the set of real symmetric positive semidefinite matrices
of order $n$. For symmetric matrices $U$ and $V$ of the same order,
$U\preceq V$ means that $V-U$ is positive semidefinite. For a matrix $M$,
$\ker M$, $\operatorname{ran}M$, and $M^\dagger$ denote its null space,
range, and Moore--Penrose pseudoinverse, respectively.
For a subspace $\mathcal E$, we denote its orthogonal complement by
$\mathcal E^\perp$.

For a nonempty convex set $C$, we denote its relative interior by
$\operatorname{ri}C$ and its indicator function by $\delta_C$, with
$\delta_C(x)=0$ for $x\in C$ and $\delta_C(x)=+\infty$ otherwise.
If $C$ is also closed, $\Pi_C$ denotes the Euclidean projection onto $C$.

For a proper lower semicontinuous convex function $g$, we denote its
effective domain by $\operatorname{dom}g$. For $y\in\operatorname{dom}g$,
we define its subdifferential by
\[
 \partial g(y)=\{v:g(z)\ge g(y)+\ip{v}{z-y}\ \text{for all }z\}
\]
and set $\partial g(y)=\varnothing$ otherwise.
We denote the recession function of $g$ by $g^{0+}$.
By Rockafellar~\cite[Theorem~8.5]{Rockafellar70}, for any
$y\in\operatorname{dom}g$ and $w\in\R^{n_2}$,
\[
 (g^{0+})(w)=\lim_{\tau\to+\infty}
 \frac{g(y+\tau w)-g(y)}{\tau}.
\]
The limit is independent of the choice of $y\in\operatorname{dom}g$.

For a convex function $h$ that is differentiable on the whole space,
$y$ minimizes $g+h$ if and only if
$0\in\partial g(y)+\nabla h(y)$.
We denote the convex conjugate of $g$ by
$g^*(w)=\sup_y\{\ip{w}{y}-g(y)\}$.

\subsection{Problem Formulation}
We specialize \eqref{eq:general-convex-model} to the quadratic
composite problem with $F=f$ and $G=g$:
\begin{equation}\label{eq:problem}
 \min_{x\in\R^{n_1},\,y\in\R^{n_2}}
 \{ f(x)+g(y):Ax+By=c\},
 \qquad f(x)=\tfrac12 x^\top Qx+d^\top x,
\end{equation}
where $Q\in\mathbb S_+^{n_1}$, $d\in\R^{n_1}$, and
$g:\R^{n_2}\to\R\cup\{+\infty\}$ is proper, lower semicontinuous,
and convex.

For fixed $\beta>0$ and $\gamma>0$, let $u^k=\lambda^k/\beta$
denote the scaled multiplier. Given arbitrary
$y^0\in\R^{n_2}$ and $u^0\in\R^m$, multiplier-relaxed ADMM
performs the following updates for $k\in\mathbb N_0$:
\begin{equation}\label{eq:admm}
\left\{\begin{aligned}
 x^{k+1}&\in \argmin_{x}
 \left\{f(x)+\frac{\beta}{2}\norm{Ax+By^k-c-u^k}^2\right\},\\
 y^{k+1}&\in \argmin_{y}
 \left\{g(y)+\frac{\beta}{2}\norm{Ax^{k+1}+By-c-u^k}^2\right\},\\
 u^{k+1}&=u^k-\gamma(Ax^{k+1}+By^{k+1}-c).
\end{aligned}\right.
\end{equation}

We next state the KKT conditions for \eqref{eq:problem} in terms
of the scaled multiplier.

\begin{definition}[Scaled KKT point]\label{def:kkt}
For $\beta>0$, a triple $(x^\star,y^\star,u^\star)$ is a scaled KKT
point of \eqref{eq:problem} if
\begin{equation}\label{eq:kkt}
 Ax^\star+By^\star=c,\qquad
 Qx^\star+d=\beta A^\top u^\star,\qquad
 \beta B^\top u^\star\in\partial g(y^\star).
\end{equation}
\end{definition}

The unscaled multiplier is $\lambda^\star=\beta u^\star$. Thus existence
of a scaled KKT point is independent of the choice of $\beta$.

\subsection{Assumptions and Main Result}\label{opti}

The convergence analysis relies on the following solvability
assumptions.

\begin{assumption}\label{AS1}
\leavevmode
\begin{enumerate}[label=\textup{(\roman*)},leftmargin=2.2em]
\item The KKT system \eqref{eq:kkt} admits a solution.
\item For every $\beta>0$ and every proximal center $a\in\R^m$,
\begin{equation}\label{eq:y-attains}
 \argmin_{y}\left\{g(y)+\frac{\beta}{2}\norm{By-a}^2\right\}
 \ne\varnothing.
\end{equation}
\end{enumerate}
\end{assumption}

Proposition~\ref{prop:attainment-chain} shows that it suffices to
check \eqref{eq:y-attains} for every center at one fixed positive
penalty parameter.

\begin{theorem}[Global convergence of multiplier-relaxed ADMM]\label{thm:main}
Suppose Assumption~\ref{AS1} holds. Fix $\beta>0$ and $\gamma\in(0,2)$.
For every $y^0\in\R^{n_2}$ and $u^0\in\R^m$, both subproblems in
\eqref{eq:admm} attain their minima at every iteration.
Any sequence generated by \eqref{eq:admm} satisfies the
following conclusions.
\begin{enumerate}[label=\textup{(\alph*)}]
\item There is a scaled KKT point $(x^\infty,y^\infty,u^\infty)$ such that
\begin{equation}\label{eq:image-convergence}
 Ax^{k+1}\to Ax^\infty,\qquad
 By^{k+1}\to By^\infty,\qquad u^k\to u^\infty.
\end{equation}
The unscaled multiplier sequence $\{\lambda^k\}$, with $\lambda^k=\beta u^k$,
converges to a dual
solution $\beta u^\infty$.
\item The sequence of objective values $\{f(x^{k+1})+g(y^{k+1})\}$
converges to the
optimal value of \eqref{eq:problem}.
\item The sequence $\{x^{k+1}\}$ converges if $Q+\beta A^\top A$ is
positive definite or each $x$-update selects its minimum-norm
minimizer. The sequence $\{y^{k+1}\}$ converges if $B$ has full
column rank or $g$ is strongly convex. If both sequences converge,
their limits together with $u^\infty$ form a scaled KKT point.
\end{enumerate}
\end{theorem}

We prove Theorem~\ref{thm:main} in Section~\ref{sec:convergence}.
Example~\ref{ex:free} illustrates why convergence of the images
alone does not imply convergence of the primal variables.

\subsection{Verifying the Assumptions}

If \eqref{eq:problem} has a solution and there is a feasible pair
$(x,y)$ with $y\in\operatorname{ri}(\operatorname{dom}g)$, the convex
subdifferential sum rule
(Bertsekas~\cite[Proposition~5.4.6]{Bertsekas2009}) applied to
the objective and the indicator of
the affine constraint gives Assumption~\ref{AS1}(i). Indeed, the normal
space to this constraint is the range of $[A\ B]^\top$. Hence at a
solution the sum rule gives precisely the two stationarity relations
in \eqref{eq:kkt} with $u^\star=\lambda^\star/\beta$ for some
multiplier $\lambda^\star$.

Assumption~\ref{AS1}(i) ensures that the infimum in
\eqref{eq:y-attains} is finite. Indeed, the subgradient inequality
at $y^\star$ and completion of the square give
\[
 \begin{aligned}
 g(y)+\frac{\beta}{2}\norm{By-a}^2
 &\ge g(y^\star)+\ip{\lambda^\star}{a-By^\star}-\frac{\norm{\lambda^\star}^2}{2\beta}
 +\frac{\beta}{2}\norm{By-a+\lambda^\star/\beta}^2.
 \end{aligned}
\]
If $B$ has full column rank, the displayed lower bound implies
coercivity of the objective in \eqref{eq:y-attains}. The same
conclusion holds if $g$ is coercive. In either case, the objective
is proper, lower semicontinuous, and coercive. Hence
\eqref{eq:y-attains} holds by Weierstrass' theorem
(Bertsekas~\cite[Proposition~3.2.1(3)]{Bertsekas2009}).

Chen, Sun, and Toh \cite[Proposition~2.1(b) and Corollary~2.1]{CST17}
give a criterion that only tests directions in $\ker B$.
For every $\beta>0$ and $a\in\R^m$, the minimizer set in
\eqref{eq:y-attains} is nonempty and bounded if and only if
$(g^{0+})(w)>0$ for every nonzero $w\in\ker B$.
In particular, a nonempty bounded solution
set of \eqref{eq:problem} suffices for Assumption~\ref{AS1}(ii).
Indeed, if a nonzero $w\in\ker B$ satisfies
$(g^{0+})(w)\leq 0$, then for any primal solution $(x^\star,y^\star)$
and every $\tau\geq 0$, the pair $(x^\star,y^\star+\tau w)$ is
feasible and
$g(y^\star+\tau w)\leq g(y^\star)+\tau (g^{0+})(w)\leq g(y^\star)$.
Thus every such pair is a primal solution, contradicting
boundedness of the solution set.
Assumption~\ref{AS1}(ii) only requires attainment of the
subproblem minimum, not strong convexity, coercivity, or boundedness of
the minimizer set. For example, let $B=\operatorname{diag}(1,0)$
and $g(y_1,y_2)=y_1^4$. For every $\beta>0$ and $a=(a_1,a_2)\in\R^2$,
after dropping the constant $\beta a_2^2/2$, the subproblem reduces to
minimizing $y_1^4+\frac{\beta}{2}(y_1-a_1)^2$ over $y_1\in\R$, with
$y_2$ arbitrary. Its minimizer set is nonempty and unbounded despite
the rank deficiency of $B$ and the lack of strong convexity or
coercivity of $g$.
If $g$ is polyhedral, Assumption~\ref{AS1}(i)
implies Assumption~\ref{AS1}(ii) for any $B$; see
Proposition~\ref{prop:attainment-chain} and the discussion following it.

Chen, Sun, and Toh \cite[Example~3.1]{CST17} showed that a saddle point
alone need not ensure subproblem attainment. The following example
shows that Assumption~\ref{AS1}(i) can hold while
Assumption~\ref{AS1}(ii) fails even when $f$ is strongly convex
and quadratic.
\begin{example}\label{ex:y-nonattainment}
Let $x\in\R$, $y=(y_1,y_2)\in\R^2$, and take
\[
 \begin{gathered}
 A=1,\qquad B=\begin{bmatrix}1&0\end{bmatrix},\qquad c=0,\\
 f(x)=\tfrac12 x^2,\qquad g(y_1,y_2)=\sqrt{y_1^2+y_2^2}-y_2.
 \end{gathered}
\]
The function $g$ is convex because it is the sum of the
Euclidean norm and a linear function.
Both $f$ and $g$ are nonnegative and vanish at the feasible pair
$(x^\star,y^\star)=(0,(0,0))$. Since $\nabla f(0)=0$ and
$0\in\partial g(0,0)$, this pair together with $u^\star=0$
satisfies \eqref{eq:kkt}.

For $a=1$ and any $\beta>0$, the objective $\Phi_\beta(y):=g(y)+\frac{\beta}{2}\norm{By-a}^2$ in
\eqref{eq:y-attains} satisfies
\[
 \Phi_\beta(y_1,y_2)
 =\sqrt{y_1^2+y_2^2}-y_2+\frac{\beta}{2}(y_1-1)^2\geq0.
\]
Moreover,
\[
 \Phi_\beta(1,y_2)
 =\frac{1}{\sqrt{1+y_2^2}+y_2}\longrightarrow0
 \quad\text{as }y_2\to+\infty.
\]
Thus, the infimum of $\Phi_\beta$ is zero, but it is not attained.
To see that this proximal center can arise in \eqref{eq:admm},
set $\beta=1$, $y^0=(2,0)$, and $u^0=0$. The first $x$-update
gives $x^1=-1$, so $c-Ax^1+u^0=1$. More generally, with the same
initialization and any $\beta>0$, the center is
$a=2\beta/(1+\beta)>0$. The objective in \eqref{eq:y-attains}
tends to zero along $(a,y_2)$ as $y_2\to+\infty$, but a zero value
would require both $y_1=a$ and $y_1=0$.
\end{example}

In Example~\ref{ex:y-nonattainment}, the iteration stops at the first
$y$-update. In the next example, every update along the trajectory has a minimizer.
The second subproblem fails to attain its minimum at the limiting
center, and no primal solution realizes the limiting images.

\begin{example}[An unattained minimum at the limiting center]
\label{ex:limit-center}
Let $x,z\in\R^2$, $y=(z,w)$ with $w\in\R$, and impose $x-z=0$.
Thus $A=I$, $By=-z$, and $c=0$. Set
\[
 f(x)=\tfrac12 x_2^2,\qquad g(y)=\delta_C(z,w),
\]
where
\[
 C=\{(z,w): z\ge0,\ z_1+z_2>0,\ w\ge 1/(z_1+z_2)\}.
\]
The function $s\mapsto 1/s$ on $s>0$, extended by $+\infty$
elsewhere, is closed and convex. The last two conditions in the
definition of $C$ require $(z_1+z_2,w)$ to belong to its epigraph.
Hence $C$ is closed and convex.
At $x=z=(1,0)$ and $w=1$, the KKT conditions hold with $u=0$.

Take $\beta=\gamma=1$, $z^0=(0,1)$, $w^0=1$, and $u^0=0$.
When $u^k=0$, the first update gives
$x^{k+1}=(z_1^k,z_2^k/2)$. Set $z^{k+1}=x^{k+1}$ and choose the
smallest feasible $w^{k+1}$. Both $g(y^{k+1})$ and the penalty
$\tfrac12\norm{z^{k+1}-x^{k+1}}^2$ then vanish, so $y^{k+1}$
is a minimizer of the second subproblem.
Hence $u^{k+1}=0$, and induction gives
\[
 x^k=z^k=(0,2^{-k}),\qquad w^k=2^k,\qquad u^k=0
 \quad(k\ge1).
\]
Since $a^k=c-Ax^{k+1}+u^k=-x^{k+1}$, the sequence of centers
$\{a^k\}$ converges to zero.
At the limiting center $a=0$, the second subproblem reduces to
minimizing $\tfrac12\norm{z}^2$ over $C$.
Its infimum is zero but is not attained, since $C$ contains no
point with $z=0$. Thus, although every subproblem along the trajectory
admits a minimizer and both constraint images converge
to zero, no primal solution realizes these limiting
images.
\end{example}

Conversely, the second subproblem may attain its minimum for every
positive penalty parameter and every center even when no KKT point exists.
\begin{example}\label{ex:primal-no-kkt}
Let $x\in\R$, $y\in\R$, and take
\[
 \begin{gathered}
 A=\begin{pmatrix}1\\0\end{pmatrix},\qquad
 B=\begin{pmatrix}0\\1\end{pmatrix},\qquad
 c=\begin{pmatrix}0\\0\end{pmatrix},\\
 f(x)=\tfrac12x^2,\qquad
 g(y)=\begin{cases}
 -\sqrt{y},&y\geq0,\\
 +\infty,&y<0.
 \end{cases}
 \end{gathered}
\]
The objective in \eqref{eq:y-attains} is lower semicontinuous
and coercive for every $\beta>0$ and $a\in\R^2$. The only feasible
pair is $(0,0)$, but $\partial g(0)=\varnothing$, since any
$v\in\partial g(0)$ would satisfy $v\le-1/\sqrt y$ for all $y>0$.
Thus Assumption~\ref{AS1}(ii) holds and (i) fails.
\end{example}

Appendix~\ref{app:solvability} gives an exact
penalty characterization of Assumption~\ref{AS1}(i) and a
subdifferential characterization of Assumption~\ref{AS1}(ii).

\section{Preparation for the Convergence Analysis}\label{sec:images}

When a subproblem has several minimizers, the next subproblem
depends on the chosen minimizer only through its constraint image.
Specifically, in \eqref{eq:admm}, the first subproblem uses $y^k$
only through $By^k$, and the second uses $x^{k+1}$ only through
$Ax^{k+1}$. We therefore introduce the variables
$s^{k+1}=Ax^{k+1},\; t^k=c-By^k$.
At step $k+1$, feasibility is equivalent to $s^{k+1}=t^{k+1}$. We show that the pair $(t^k,u^k)$
determines $(s^{k+1},t^{k+1},u^{k+1})$ uniquely.

For general convex objectives, Liu, Dai, and Wen
\cite[Lemma~3.1]{LDW26} expressed the image updates as proximal
steps for the biconjugates of the marginal functions along any
well-defined trajectory, assuming a KKT point exists.
Assumption~\ref{AS1}(ii) also ensures attainment of the second subproblem at the proximal center associated with any fixed point of the constraint-space iteration.
Proposition~\ref{prop:fixed} uses this fact to recover a primal
solution. Example~\ref{ex:limit-center} shows why attainment at this
center matters.

\begin{lemma}[Quadratic block]\label{lem:first}
Suppose Assumption~\ref{AS1}(i) holds. Let $M=Q+\beta A^\top A$ and
$H=\beta AM^\dagger A^\top$. For every $t^k,u^k\in\R^m$, the problem
\[
 \min_x\ \left\{ f(x)+\tfrac{\beta}{2}\norm{Ax-t^k-u^k}^2\right\}
\]
has a minimizer. All minimizers $x^{k+1}$ give the same image
\begin{equation}\label{eq:H}
 s^{k+1}=H(t^k+u^k)-AM^\dagger d.
\end{equation}
Moreover, $H$ is self-adjoint and $0\preceq H\preceq I$.
\end{lemma}

\begin{proof}
The first-order optimality condition is
\begin{equation}\label{eq:xopt}
 Mx^{k+1}=\beta A^\top(t^k+u^k)-d.
\end{equation}
Since $Q\succeq0$ and $\beta>0$, we have
$\ker M=\ker Q\cap\ker A$. For any $z\in\ker M$, stationarity at a
scaled KKT point yields
\[
 d^\top z=\beta\ip{u^\star}{Az}-\ip{x^\star}{Qz}=0.
\]
Thus both terms on the right of \eqref{eq:xopt} are orthogonal to
$\ker M$. As $M$ is symmetric, this right-hand side belongs to
$\operatorname{ran}M$. Any two solutions differ by an element of
$\ker M\subseteq\ker A$. Applying $A$ to the minimum-norm solution
$M^\dagger(\beta A^\top(t^k+u^k)-d)$ gives \eqref{eq:H} for every
minimizer.
Let $T=\sqrt{\beta}\,A(M^\dagger)^{1/2}$.
Then $H=TT^\top$, and the inequality $\beta A^\top A\preceq M$ gives
\[
 T^\top T\preceq (M^\dagger)^{1/2}M(M^\dagger)^{1/2}\preceq I.
\]
Thus $\norm T\le1$ and
$\norm H=\norm T^2\le1$.
\end{proof}

For the second block, set $w=s^{k+1}-u^k$. To compare the images at
two different arguments, we let $w$ vary over $\R^m$ and define
$\mathcal P(w)=c-By_w$, where
\begin{equation}\label{eq:image-prox}
 y_w\in\argmin_y\left\{g(y)+\frac{\beta}{2}\norm{c-By-w}^2\right\}.
\end{equation}
For the corresponding formula in terms of the marginal
function $g_B(z)=\inf\{g(y):By=z\}$, see Themelis and Patrinos
\cite[Proposition~5.2(ii)--(iii)]{TP20}. The next lemma extends the firm
nonexpansiveness property of the projection in Example~\ref{ex:coupling}
to the map $\mathcal P$.

\begin{lemma}[Convex block]\label{lem:second}
Under Assumption~\ref{AS1}(ii), the mapping $\mathcal P$ is
single-valued and firmly nonexpansive. That is, for all
$w,\widetilde w\in\R^m$,
\begin{equation}\label{eq:firm}
 \norm{\mathcal P(w)-\mathcal P(\widetilde w)}^2
 \le \ip{\mathcal P(w)-\mathcal P(\widetilde w)}{w-\widetilde w}.
\end{equation}
\end{lemma}
\begin{proof}
Existence of $y_w$ follows from \eqref{eq:y-attains} with $a=c-w$.
If two minimizers have different images under $B$, convexity of $g$
and strict convexity of the penalty in $By$ give a strictly smaller
objective value at their midpoint. Thus $\mathcal P$ is single-valued.
The optimality condition for $y_w$ reads
\begin{equation}\label{eq:proxopt}
 \beta B^\top(\mathcal P(w)-w)\in\partial g(y_w).
\end{equation}
For $\Delta=\mathcal P(w)-\mathcal P(\widetilde w)$ we have
$B(y_w-y_{\widetilde w})=-\Delta$. Monotonicity of $\partial g$
applied to the two subgradients in \eqref{eq:proxopt} gives
\[
 0\le\beta\ip{\Delta-(w-\widetilde w)}{-\Delta}
   =\beta\bigl(\ip{\Delta}{w-\widetilde w}-\norm{\Delta}^2\bigr),
\]
which proves \eqref{eq:firm}.
\end{proof}

Combining Lemmas~\ref{lem:first} and~\ref{lem:second} with the multiplier update gives
\begin{equation}\label{eq:image-iteration}
\left\{\begin{aligned}
 s^{k+1}&=H(t^k+u^k)-AM^\dagger d,\\
 t^{k+1}&=\mathcal P(s^{k+1}-u^k),\\
 u^{k+1}&=u^k-\gamma(s^{k+1}-t^{k+1}).
\end{aligned}\right.
\end{equation}
In particular, \eqref{eq:image-iteration} defines a continuous map from
$(t^k,u^k)$ to $(t^{k+1},u^{k+1})$, since \eqref{eq:firm} implies
that $\mathcal P$ is $1$-Lipschitz. We next characterize its fixed
points without taking limits of the primal blocks.

\begin{proposition}\label{prop:fixed}
Let Assumption~\ref{AS1} hold and $\gamma>0$. A pair $(\overline t,\overline u)$
is a fixed point of \eqref{eq:image-iteration} if and only if there are
$\overline x,\overline y$ such that $(\overline x,\overline y,\overline u)$ is a scaled KKT point
and $\overline t=A\overline x=c-B\overline y$.
\end{proposition}
\begin{proof}
Suppose first that \eqref{eq:kkt} holds and set
$t^\star=Ax^\star=c-By^\star=s^\star$.
The stationarity condition $Qx^\star+d=\beta A^\top u^\star$ gives
\begin{equation}\label{eq:xopt-star}
 Mx^\star=\beta A^\top(t^\star+u^\star)-d.
\end{equation}
At $(t^k,u^k)=(t^\star,u^\star)$, \eqref{eq:xopt-star} shows that
$x^\star$ satisfies \eqref{eq:xopt}. Lemma~\ref{lem:first} therefore gives $s^\star=H(t^\star+u^\star)-AM^\dagger d$.
The last inclusion in \eqref{eq:kkt}
is the optimality condition for $y^\star$ in \eqref{eq:image-prox}
with $w=t^\star-u^\star$. Consequently $t^\star=\mathcal P(s^\star-u^\star)$.
Thus, the pair $(t^\star,u^\star)$
is a fixed point of \eqref{eq:image-iteration}.

Conversely, let $(\overline t,\overline u)$ be a fixed point and set
$\overline s=H(\overline t+\overline u)-AM^\dagger d$.
The last equation in \eqref{eq:image-iteration}
and $\gamma>0$ give $\overline s=\overline t$. By Lemma~\ref{lem:first},
\begin{equation}\label{eq:recover}
 \begin{aligned}
 \overline x&=M^\dagger\bigl(\beta A^\top(\overline t+\overline u)-d\bigr),\\
 M\overline x&=\beta A^\top(\overline t+\overline u)-d,\qquad
 A\overline x=\overline t.
 \end{aligned}
\end{equation}
Substitution of $M=Q+\beta A^\top A$ gives
$Q\overline x+d=\beta A^\top\overline u$. Choose $\overline y$ in
\eqref{eq:image-prox} with $w=\overline t-\overline u$. Since
$\mathcal P(\overline t-\overline u)=\overline t$, we have $c-B\overline y=\overline t$,
and \eqref{eq:proxopt} gives $\beta B^\top\overline u\in\partial g(\overline y)$.
This proves the claim.
\end{proof}

\section{Finite-Horizon Estimates}\label{sec:bound}

We derive the finite-horizon estimate that underlies the convergence
proof. To begin, we compare the iterates with an arbitrary fixed point.
Since the eventual limit need not be this fixed point, we require an
estimate valid on every interval $\{\ell,\ldots,\ell+N-1\}$, with
constants independent of both $\ell$ and $N$. Once a cluster point
has been identified, we can use it as the reference point and take
$\ell$ along the convergent subsequence.

\subsection{The Inequality in the Constraint Space}

Let Assumption~\ref{AS1} hold. Fix $\beta>0$, $\gamma\in(0,2)$, and
a scaled KKT point $(x^\star,y^\star,u^\star)$. Set
$t^\star=Ax^\star=c-By^\star$ and write
\[
 Y_k=t^k-t^\star,\qquad U_k=u^k-u^\star,\qquad
 E_k=s^{k+1}-t^\star,\qquad p_k=Y_{k+1}.
\]
In particular, $E_k-p_k$ is the feasibility residual at iteration
$k+1$. Comparing \eqref{eq:image-iteration} at $(t^k,u^k)$ and
$(t^\star,u^\star)$ gives
\begin{equation}\label{eq:E}
 E_k=H(Y_k+U_k),\qquad
 W_k=E_k-U_k=HY_k-(I-H)U_k.
\end{equation}
Here $W_k=(s^{k+1}-u^k)-(t^\star-u^\star)$ is the difference of the
arguments of $\mathcal P$, and $p_k$ is the corresponding difference of
the values of $\mathcal P$. Thus \eqref{eq:firm} gives
$\norm{p_k}^2\le\ip{p_k}{W_k}$. With $v_k=p_k-W_k$, this becomes
\begin{equation}\label{eq:monotone}
 \ip{p_k}{v_k}\le0 .
\end{equation}
The multiplier update gives $U_{k+1}=U_k-\gamma(E_k-p_k)$.
Substituting \eqref{eq:E} yields the recurrence
\begin{equation}\label{eq:system}
\left\{\begin{aligned}
 Y_{k+1}&=p_k,\\
 U_{k+1}&=-\gamma HY_k+(I-\gamma H)U_k+\gamma p_k,\\
 v_k&=p_k-HY_k+(I-H)U_k.
\end{aligned}\right.
\end{equation}

For any prescribed input sequence $\{p_k\}$, \eqref{eq:system} is a linear recurrence
with state sequence $\{(Y_k,U_k)\}$ and output sequence $\{v_k\}$.
Its coefficients are functions
of the same self-adjoint matrix $H$, so the recurrence separates along
the eigendirections of $H$. For the particular input generated by ADMM,
\eqref{eq:monotone} gives
\[
  2\sum_{k=\ell}^{\ell+N-1}\ip{p_k}{v_k}\le0.
\]
Example~\ref{ex:coupling} shows why applying this inequality
to a single eigendirection can fail. We shall derive lower bounds for
the contributions to the sum using only \eqref{eq:system}. This allows
us to work with arbitrary inputs until we have added the contributions.

Nishihara et al. \cite[Algorithm~2 and Proposition~4]{Nishihara15}
also used the second constraint image and the scaled multiplier as the
state in their analysis of over-relaxed ADMM. Notarnicola and Falsone
\cite{NF22} analyzed ADMM for constraint-coupled problems by separating
the multiplier update from the nonlinear minimization step.
In \eqref{eq:system}, the linear recurrence incorporates the quadratic
minimization through $H$. For the finite-horizon estimate we use
the second update only through \eqref{eq:monotone}. This places the
analysis within the discrete-time passivity framework
(see Hitz and Anderson~\cite{HA69} and Notarnicola and Falsone~\cite{NF22}), but leaves the task of establishing a suitable
input--output inequality for every eigenvalue of $H$ and every
$\gamma\in(0,2)$.

\subsection{An Estimate for the Interior Eigenvalues}\label{sub:interior}

Let $e$ be a unit eigenvector of $H$ with eigenvalue $h\in(0,1)$.
For a starting index $\ell\ge0$, set
\[
 a_j=\ip{e}{Y_{\ell+j}},\quad b_j=\ip{e}{U_{\ell+j}},\quad
 q_j=\ip{e}{p_{\ell+j}},\quad \xi_j=\ip{e}{v_{\ell+j}}.
\]
Taking inner products with $e$ in \eqref{eq:system} gives the scalar
recurrence in the next lemma. Its initial state $(a_0,b_0)$ contains
the errors at iteration $\ell$ and can be nonzero.

\begin{lemma}[Scalar finite-horizon estimate]\label{lem:finite}
Let $0<h<1$ and $0<\gamma<2$. Consider
\begin{equation}\label{eq:scalar}
\left\{\begin{aligned}
 a_{j+1}&=q_j,\\
 b_{j+1}&=-\gamma h a_j+(1-\gamma h)b_j+\gamma q_j,\\
 \xi_j&=q_j-ha_j+(1-h)b_j.
\end{aligned}\right.
\end{equation}
There exist constants $\mu_h>0$ and $0\le K_h<\infty$ depending only
on $h$ and $\gamma$ such that, for every integer $N\ge1$, every
$(a_0,b_0)\in\R^2$, and every $(q_0,\ldots,q_{N-1})\in\R^N$,
the outputs $\xi_0,\ldots,\xi_{N-1}$ satisfy
\begin{equation}\label{eq:scalar_est}
 2\sum_{j=0}^{N-1}q_j\xi_j
 \ge\mu_h\sum_{j=0}^{N-1}|q_j|^2
       -K_h(|a_0|^2+|b_0|^2).
\end{equation}
\end{lemma}

\noindent\textit{Remark (Relation to passivity-based analysis).}
For the zero initial state, \eqref{eq:scalar_est} expresses input-strict passivity of \eqref{eq:scalar}, whose transfer function is
\[
 G_h(z)=\frac{1+(\gamma-1-h)z^{-1}+h(1-\gamma)z^{-2}}
                {1-(1-\gamma h)z^{-1}}.
\]
Here $z^{-1}$ denotes the unit delay. Extending the recurrence to
$h=0$ and $h=1$, we obtain, for $\gamma=1$, the transfer functions $G_0(z)=z/(z-1)$ and $G_1(z)=(z-1)/z$, which coincide with
those in the projector-based analysis of Notarnicola and Falsone~\cite[Section~3.3]{NF22}.
Lemma~\ref{lem:finite} treats the additional case of interior
eigenvalues for all $\gamma\in(0,2)$ and arbitrary initial states.

The proof in Appendix~\ref{sec:scalar-proof} gives a direct
time-domain certificate and explains the role of the interval
$(0,2)$. For a zero initial state,
the identity \eqref{eq:squares} involves the coefficients
\[
 A_h=\gamma^2h(1-h),\qquad
 B_h=(2-\gamma h)(1+h)(2-\gamma).
\]
Both are positive for $0<h<1$ and $0<\gamma<2$. The third term
in \eqref{eq:squares} is nonnegative for $1\le\gamma<2$.
For $0<\gamma<1$,
the inequality $\norm{z-L^2z}\le2\norm{z-Lz}$ for the shift $L$
allows the second term to absorb the negative contribution. For zero
input, we bound the $\ell^2$ norm of the output
in terms of the initial state, independently of $N$.

Since Lemma~\ref{lem:finite} applies only to eigenvalues
in $(0,1)$, we treat the endpoint eigenvalues $0$ and $1$
separately. We accordingly set
\begin{equation}\label{eq:spaces}
 \mathcal E_0=\ker H,\qquad
 \mathcal E_1=\ker(I-H),\qquad
 \mathcal E_*=(\mathcal E_0\oplus\mathcal E_1)^\perp.
\end{equation}
The subspaces in \eqref{eq:spaces} form an orthogonal decomposition of $\R^m$ and are
$H$-invariant. By Lemma~\ref{lem:first}, the eigenvalues on $\mathcal E_*$
belong to $(0,1)$. For $i\in\{0,*,1\}$ let $\Pi_i$ denote the orthogonal
projector onto $\mathcal E_i$, and write $z_i=\Pi_i z$,
$z_{i,k}=\Pi_i z_k$, and $z_i^k=\Pi_i z^k$.

\subsection{An Estimate on the Full Space}\label{sub:full}

For the eigenvalue one, the estimate involves the successive differences
$\{d_k\}$, where $d_k=Y_{1,k+1}-Y_{1,k}$. For the eigenvalue zero, it involves the image
errors $\{p_{0,k}\}$ themselves. The following proposition also retains two
terms at the final index. They will allow us to prove convergence
even though square summability of $\{d_k\}$ alone does not imply
convergence of $\{Y_{1,k}\}$.

\begin{proposition}[Finite-horizon estimate]\label{prop:estimate}
Suppose Assumption~\ref{AS1} holds. Fix $\beta>0$ and
$\gamma\in(0,2)$. There exist $\mu>0$ and $0\le K<\infty$ depending
only on $H$ and $\gamma$ such that for every scaled KKT point, every
sequence generated by \eqref{eq:admm}, and all integers $\ell\ge0$ and
$N\ge1$, the corresponding errors satisfy
\begin{equation}\label{eq:mainest}
\begin{aligned}
 &\norm{Y_{1,\ell+N}}^2+\gamma^{-1}\norm{U_{0,\ell+N}}^2+\sum_{k=\ell}^{\ell+N-1}
  \bigl(\mu\norm{p_{*,k}}^2+(2-\gamma)\norm{p_{0,k}}^2+\norm{d_k}^2\bigr)\\
 &\qquad\le \norm{Y_{1,\ell}}^2+\gamma^{-1}\norm{U_{0,\ell}}^2
 +K\bigl(\norm{Y_{*,\ell}}^2+\norm{U_{*,\ell}}^2\bigr).
\end{aligned}
\end{equation}
\end{proposition}

\begin{proof}
Choose an orthonormal eigenbasis of $\mathcal E_*$. Applying
Lemma~\ref{lem:finite} in each coordinate and adding the inequalities
gives
\begin{equation}\label{eq:Rest}
\begin{aligned}
 &2\sum_{k=\ell}^{\ell+N-1}\ip{p_{*,k}}{v_{*,k}}\ge\mu\sum_{k=\ell}^{\ell+N-1}\norm{p_{*,k}}^2
 -K\bigl(\norm{Y_{*,\ell}}^2+\norm{U_{*,\ell}}^2\bigr).
\end{aligned}
\end{equation}
Indeed, for $\mathcal E_*\ne\{0\}$ we may take $\mu=\min_h\mu_h$ and
$K=\max_h K_h$ over the finitely many eigenvalues on this subspace.
If $\mathcal E_*=\{0\}$, both sides of \eqref{eq:Rest} vanish,
so we may take $\mu=1$ and $K=0$.

On $\mathcal E_1$, \eqref{eq:E} gives $W_{1,k}=Y_{1,k}$. Hence
$p_{1,k}=Y_{1,k+1}$ and $v_{1,k}=d_k$. Expanding
$\norm{Y_{1,k}}^2=\norm{Y_{1,k+1}-d_k}^2$ yields
\begin{equation}\label{eq:Nident}
 \norm{Y_{1,k}}^2-\norm{Y_{1,k+1}}^2
 =\norm{d_k}^2-2\ip{p_{1,k}}{v_{1,k}} .
\end{equation}
On $\mathcal E_0$ we have $E_{0,k}=0$, and \eqref{eq:system} gives
$U_{0,k+1}=U_{0,k}+\gamma p_{0,k},\; v_{0,k}=p_{0,k}+U_{0,k}$.
In this case we expand the squared norm of the multiplier error.
Substituting $U_{0,k}=v_{0,k}-p_{0,k}$ into the cross term gives
\begin{equation}\label{eq:zero-mode}
 \frac{\norm{U_{0,k}}^2-\norm{U_{0,k+1}}^2}{\gamma}
 =(2-\gamma)\norm{p_{0,k}}^2-2\ip{p_{0,k}}{v_{0,k}} .
\end{equation}
Set $D_k=\norm{Y_{1,k}}^2+\gamma^{-1}\norm{U_{0,k}}^2$.
By orthogonality and \eqref{eq:monotone},
\[
 -2\ip{p_{0,k}}{v_{0,k}}-2\ip{p_{1,k}}{v_{1,k}}
 =2\ip{p_{*,k}}{v_{*,k}}-2\ip{p_k}{v_k}
 \ge 2\ip{p_{*,k}}{v_{*,k}}.
\]
Adding \eqref{eq:Nident} and \eqref{eq:zero-mode} and using
this inequality gives
\[
 D_k-D_{k+1}
 \ge \norm{d_k}^2+(2-\gamma)\norm{p_{0,k}}^2
       +2\ip{p_{*,k}}{v_{*,k}}.
\]
Summing from $k=\ell$ to $\ell+N-1$ gives
$D_\ell-D_{\ell+N}$ on the left. Applying \eqref{eq:Rest} to the sum
of the inner products on the right proves \eqref{eq:mainest}.
\end{proof}

\section{Global Convergence}\label{sec:convergence}

We first derive a uniform comparison bound for two trajectories of
\eqref{eq:image-iteration}. Taking the second trajectory to be a fixed
point gives convergence, whereas taking it to be the first trajectory
shifted by one step gives the last-iterate residual bound.

\begin{lemma}[Comparison of two trajectories]\label{lem:bounded}
Under the assumptions of Proposition~\ref{prop:estimate}, let
$\{Z^k\}$ and $\{\widetilde Z^k\}$
be two trajectories of \eqref{eq:image-iteration} with the same
$\beta$ and $\gamma$. Write $Z^k=(t^k,u^k)$,
$\widetilde Z^k=(\widetilde t^k,\widetilde u^k)$, and $V_k=Z^k-\widetilde Z^k$.
There is a constant $C>0$, depending only on $H$ and $\gamma$, such
that for every $\ell\ge0$,
\begin{equation}\label{eq:comparison}
 \sup_{k\ge\ell}\norm{V_k}^2+
 \sum_{k=\ell}^{\infty}\norm{V_{k+1}-V_k}^2
 \le C\norm{V_\ell}^2 .
\end{equation}
\end{lemma}
\begin{proof}
Write $V_k=(Y_k,U_k)$, where
\[
 Y_k=t^k-\widetilde t^k,\qquad
 U_k=u^k-\widetilde u^k.
\]
Set $E_k=s^{k+1}-\widetilde s^{k+1}$ and $p_k=Y_{k+1}$.
Subtracting the first-block updates in \eqref{eq:image-iteration}
cancels the constant term $-AM^\dagger d$ and gives
\[
 E_k=H(t^k+u^k)-H(\widetilde t^k+\widetilde u^k)
     =H(Y_k+U_k).
\]
The difference between the arguments of $\mathcal P$ in the two
second-block updates is
\[
 W_k=(s^{k+1}-u^k)-(\widetilde s^{k+1}-\widetilde u^k)
     =E_k-U_k=HY_k-(I-H)U_k.
\]
Thus \eqref{eq:E} holds for these differences. Since $p_k$ is the
difference between the corresponding values of $\mathcal P$,
\eqref{eq:firm} gives $\norm{p_k}^2\le\ip{p_k}{W_k}$. Setting
$v_k=p_k-W_k$ yields $\ip{p_k}{v_k}\le0$.
Subtracting the multiplier updates gives
\[
 \begin{aligned}
 U_{k+1}
 &=U_k-\gamma(E_k-p_k)\\
 &=-\gamma HY_k+(I-\gamma H)U_k+\gamma p_k.
 \end{aligned}
\]
Together with $Y_{k+1}=p_k$ and
$v_k=p_k-HY_k+(I-H)U_k$, this is precisely
\eqref{eq:system}. The proof of Proposition~\ref{prop:estimate}
uses only \eqref{eq:system} and \eqref{eq:monotone}. Hence
\eqref{eq:mainest} also holds for the differences between these
two trajectories, with the same constants.

Fix $\ell\ge0$. The right-hand side of \eqref{eq:mainest}
is bounded by $C_0\norm{V_\ell}^2$, where
$C_0=\max\{1,\gamma^{-1},K\}$. Since all terms on the
left-hand side are nonnegative, for every $N\ge1$ we have
\[
 \norm{Y_{1,\ell+N}}^2+\gamma^{-1}\norm{U_{0,\ell+N}}^2
 \le C_0\norm{V_\ell}^2
\]
and
\[
 \sum_{k=\ell}^{\ell+N-1}
 \bigl(\mu\norm{p_{*,k}}^2+(2-\gamma)\norm{p_{0,k}}^2
       +\norm{d_k}^2\bigr)
 \le C_0\norm{V_\ell}^2,
\]
where $d_k=Y_{1,k+1}-Y_{1,k}$. The first inequality bounds
$Y_{1,k}$ and $U_{0,k}$ uniformly for every $k>\ell$.
In the second inequality, use $p_k=Y_{k+1}$ and let
$N\to\infty$. Since $\mu>0$ and $2-\gamma>0$, the resulting
bound controls the sums of squared norms of $Y_{*,k}$ and
$Y_{0,k}$ from $k=\ell+1$, and of $d_k$ from $k=\ell$.
Including the initial components at $k=\ell$ in these bounds gives
\begin{equation}\label{eq:partial-comparison}
\begin{aligned}
 &\sup_{k\ge\ell}\bigl(\norm{Y_{1,k}}^2+\norm{U_{0,k}}^2\bigr)\\
 &\quad+\sum_{k=\ell}^{\infty}
 \bigl(\norm{Y_{*,k}}^2+\norm{Y_{0,k}}^2+\norm{d_k}^2\bigr)
 \le C_1\norm{V_\ell}^2,
\end{aligned}
\end{equation}
where $C_1$ depends only on $H$ and $\gamma$.

It remains to bound the multiplier components $U_{*,k}$ and
$U_{1,k}$. Let $H_*$ be the restriction of $H$ to $\mathcal E_*$.
Projecting the multiplier recurrence in \eqref{eq:system} onto
$\mathcal E_*$ and $\mathcal E_1$, respectively, gives
\[
 \begin{aligned}
 U_{*,k+1}&=(I-\gamma H_*)U_{*,k}+\gamma(p_{*,k}-H_*Y_{*,k}),\\
 U_{1,k+1}&=(1-\gamma)U_{1,k}+\gamma d_k.
 \end{aligned}
\]
On each nonzero subspace, the linear part of the recurrence
has norm less than one, since $|1-\gamma h|<1$ for
$0<h\le1$. Both inhomogeneous terms are square summable.
Indeed, using $p_{*,k}=Y_{*,k+1}$, $\norm{H_*}\le1$, and
\eqref{eq:partial-comparison}, we obtain
\[
 \begin{aligned}
 \sum_{k=\ell}^\infty\gamma^2\norm{p_{*,k}-H_*Y_{*,k}}^2
 &\le 4\gamma^2\sum_{k=\ell}^\infty\norm{Y_{*,k}}^2\\
 &\le 4\gamma^2 C_1\norm{V_\ell}^2,\\
 \sum_{k=\ell}^\infty\gamma^2\norm{d_k}^2
 &\le \gamma^2 C_1\norm{V_\ell}^2.
 \end{aligned}
\]
If a subspace is zero, the corresponding component vanishes.

For a recurrence $w_{k+1}=Sw_k+e_k$ with $\norm{S}<1$, write
\[
 (w_\ell,\ldots,w_n)
 =(w_\ell,e_\ell,\ldots,e_{n-1})
  +(0,Sw_\ell,\ldots,Sw_{n-1}).
\]
The triangle inequality in the product space gives
\[
 \begin{aligned}
 \left(\sum_{k=\ell}^n\norm{w_k}^2\right)^{1/2}
 &\le\left(\norm{w_\ell}^2+
       \sum_{k=\ell}^{n-1}\norm{e_k}^2\right)^{1/2}+\norm{S}\left(\sum_{k=\ell}^n\norm{w_k}^2\right)^{1/2}.
 \end{aligned}
\]
Rearranging and squaring, we obtain
\[
 \sum_{k=\ell}^n\norm{w_k}^2
 \le\frac{\norm{w_\ell}^2+
          \sum_{k=\ell}^{n-1}\norm{e_k}^2}{(1-\norm{S})^2}.
\]
Letting $n\to\infty$ and applying this estimate to the two
multiplier recurrences above yields
\[
 \sum_{k=\ell}^{\infty}
 \bigl(\norm{U_{*,k}}^2+\norm{U_{1,k}}^2\bigr)
 \le C_2\norm{V_\ell}^2,
\]
where $C_2$ depends only on $H$ and $\gamma$.

By orthogonality, this estimate and \eqref{eq:partial-comparison}
bound $\sup_{k\ge\ell}\norm{V_k}^2$ by a constant multiple of
$\norm{V_\ell}^2$. To bound the successive differences, note that
for each of the four square-summable component sequences
$\{Y_{0,k}\}$, $\{Y_{*,k}\}$, $\{U_{*,k}\}$, and $\{U_{1,k}\}$,
denoted generically by $\{w_k\}$,
\[
 \sum_{k=\ell}^\infty\norm{w_{k+1}-w_k}^2
 \le 4\sum_{k=\ell}^\infty\norm{w_k}^2.
\]

For the remaining two components, we have
\[
 Y_{1,k+1}-Y_{1,k}=d_k,\qquad
 U_{0,k+1}-U_{0,k}=\gamma p_{0,k}.
\]
Since $p_{0,k}=Y_{0,k+1}$, \eqref{eq:partial-comparison} gives
\[
 \begin{aligned}
 \sum_{k=\ell}^{\infty}
 \norm{Y_{1,k+1}-Y_{1,k}}^2
 &=
 \sum_{k=\ell}^{\infty}\norm{d_k}^2
 \le C_1\norm{V_\ell}^2,\\
 \sum_{k=\ell}^{\infty}
 \norm{U_{0,k+1}-U_{0,k}}^2
 &=
 \gamma^2\sum_{k=\ell}^{\infty}
 \norm{Y_{0,k+1}}^2
 \le \gamma^2 C_1\norm{V_\ell}^2.
 \end{aligned}
\]
Adding the six componentwise bounds and using orthogonality
proves \eqref{eq:comparison}.
\end{proof}

\begin{proof}[Proof of Theorem~\ref{thm:main}]
Both subproblems attain their minima by Lemma~\ref{lem:first} and Assumption~\ref{AS1}(ii).

\emph{(a)} By Proposition~\ref{prop:fixed}, a scaled KKT point gives
a fixed point of \eqref{eq:image-iteration}. Use this fixed point as
the constant trajectory $\{\widetilde Z^k\}$ in Lemma~\ref{lem:bounded}.
Taking $\ell=0$ in \eqref{eq:comparison} shows that $\{Z^k\}=\{(t^k,u^k)\}$
is bounded and $\sum_{k=0}^\infty\norm{Z^{k+1}-Z^k}^2<\infty$.
The multiplier update therefore gives
\begin{equation}\label{eq:residuals}
 s^{k+1}-t^{k+1}=-\gamma^{-1}(u^{k+1}-u^k)\to0,\qquad
 t^{k+1}-t^k\to0 .
\end{equation}
Choose a subsequence $\{Z^{k_j}\}$ converging to
$\overline Z=(\overline t,\overline u)$.
Then $Z^{k_j+1}\to\overline Z$ as well. By continuity of
\eqref{eq:image-iteration}, $\overline Z$ is a fixed point.
Proposition~\ref{prop:fixed} gives a scaled KKT point
$(\overline x,\overline y,\overline u)$ with
$A\overline x=\overline t=c-B\overline y$.
We choose $\overline x$ as in \eqref{eq:recover}.

Apply \eqref{eq:comparison} again, now with
$\widetilde Z^k=\overline Z$ and $\ell=k_j$. Then
\[
 \sup_{k\ge k_j}\norm{Z^k-\overline Z}^2
 \le C\norm{Z^{k_j}-\overline Z}^2\longrightarrow0 .
\]
It follows that the entire sequence $\{Z^k\}$ converges to $\overline Z$.
In particular,
\begin{equation}\label{eq:state-limit}
 t^k\to\overline t,\qquad u^k\to\overline u.
\end{equation}
By \eqref{eq:residuals}, $s^{k+1}\to\overline t$. This proves
\eqref{eq:image-convergence} with
$(x^\infty,y^\infty,u^\infty)=(\overline x,\overline y,\overline u)$.

For any $x,y$, the two stationarity relations and feasibility give
\[
 f(x)+g(y)-\beta\ip{\overline u}{Ax+By-c}\ge f(\overline x)+g(\overline y).
\]
Equality holds at $(\overline x,\overline y)$. This proves primal optimality of
$(\overline x,\overline y)$ and dual optimality of $\beta\overline u$, the limit of
$\{\lambda^k\}$.

\emph{(b)} Consider the minimum-norm solution of \eqref{eq:xopt},
\[
 x_{\min}^{k+1}=M^\dagger\bigl(\beta A^\top(t^k+u^k)-d\bigr)
 \longrightarrow \overline x.
\]
Every other solution differs from it by a vector in $\ker Q\cap\ker A$.
As shown in Lemma~\ref{lem:first}, $d$ is orthogonal to this subspace.
Hence
\[
 f(x^{k+1})=f(x_{\min}^{k+1})\longrightarrow f(\overline x).
\]

For the other block, use the subgradients $\beta B^\top\overline u$ at
$\overline y$ and $\beta B^\top(u^k-s^{k+1}+t^{k+1})$ at $y^{k+1}$
from \eqref{eq:proxopt}. The two subgradient inequalities give
\[
 \begin{aligned}
 \beta\ip{\overline u}{B(y^{k+1}-\overline y)}
 &\le g(y^{k+1})-g(\overline y)\\
 &\le\beta\ip{u^k-s^{k+1}+t^{k+1}}{B(y^{k+1}-\overline y)}.
 \end{aligned}
\]
Both bounds tend to zero since $B(y^{k+1}-\overline y)=\overline t-t^{k+1}\to0$
and $u^k-s^{k+1}+t^{k+1}\to\overline u$. Hence
\begin{equation}\label{eq:g-limit}
 g(y^{k+1})\to g(\overline y).
\end{equation}

Combining this limit with $f(x^{k+1})\to f(\overline x)$ gives
$f(x^{k+1})+g(y^{k+1})\to f(\overline x)+g(\overline y)$.
By part~(a), the limit is the optimal value.

\emph{(c)} Under either condition on the first update,
$x^{k+1}=x_{\min}^{k+1}\to\overline x$ by (b). If $B$ has full column
rank, $y^{k+1}=B^\dagger By^{k+1}\to\overline y$.
If $g$ is strongly convex with modulus $\alpha>0$,
take arbitrary minimizers $y_w$ and $y_{\widetilde w}$
in \eqref{eq:image-prox} at arguments $w$ and $\widetilde w$,
allowing the arguments to coincide. Applying strong monotonicity of
$\partial g$ to the subgradients in \eqref{eq:proxopt} gives
\[
 \alpha\norm{y_w-y_{\widetilde w}}^2
 +\beta\norm{B(y_w-y_{\widetilde w})}^2
 \le \beta\ip{B(y_w-y_{\widetilde w})}{\widetilde w-w}.
\]
Setting $\widetilde w=w$ proves uniqueness for each argument.
We drop the second term on the left and apply the Cauchy--Schwarz
inequality to obtain
\[
 \alpha\norm{y_w-y_{\widetilde w}}^2
 \le \beta\norm{B}\norm{y_w-y_{\widetilde w}}\norm{w-\widetilde w}.
\]
If $y_w\ne y_{\widetilde w}$, division by
$\alpha\norm{y_w-y_{\widetilde w}}$ yields
\[
 \norm{y_w-y_{\widetilde w}}\le(\beta\norm{B}/\alpha)\norm{w-\widetilde w}.
\]
This bound also holds when the two minimizers coincide.
Since $s^{k+1}-u^k\to\overline t-\overline u$, it follows that
$y^{k+1}\to\overline y$.

More generally, suppose that $x^{k+1}\to\widehat x$ and
$y^{k+1}\to\widehat y$. These limits may differ from $\overline x$
and $\overline y$, so we verify the KKT conditions directly.

Passing to the limit in the first relation in \eqref{eq:residuals} gives
$A\widehat x+B\widehat y=c$.
By \eqref{eq:xopt} and \eqref{eq:state-limit},
\[
 (Q+\beta A^\top A)\widehat x=\beta A^\top(\overline t+\overline u)-d.
\]
By part~(a), $A\widehat x=\overline t$. Canceling
$\beta A^\top\overline t$ gives the first stationarity condition
$Q\widehat x+d=\beta A^\top\overline u$.

For the second stationarity condition, we first use lower
semicontinuity of $g$ and \eqref{eq:g-limit} to obtain
\[
 g(\widehat y)\le\liminf_{k\to\infty}g(y^{k+1})=g(\overline y)<\infty.
\]
Thus $\widehat y\in\operatorname{dom}g$. For any $y\in\operatorname{dom}g$,
the subgradient inequality at $y^{k+1}$ gives
\[
 g(y)\ge g(y^{k+1})+\beta\ip{u^k-s^{k+1}+t^{k+1}}{B(y-y^{k+1})}.
\]
Since $u^k-s^{k+1}+t^{k+1}\to\overline u$ and
$y^{k+1}\to\widehat y$, passing to the limit and using
\eqref{eq:g-limit} gives
\[
\begin{aligned}
 g(y)&\ge g(\overline y)+\beta\ip{\overline u}{B(y-\widehat y)}\\
 &\ge g(\widehat y)+\beta\ip{\overline u}{B(y-\widehat y)}.
\end{aligned}
\]
The resulting subgradient inequality also holds for $y\notin\operatorname{dom}g$,
since then $g(y)=+\infty$. By the definition of the subdifferential,
$\beta B^\top\overline u\in\partial g(\widehat y)$.
Thus $(\widehat x,\widehat y,\overline u)$ satisfies all three relations in \eqref{eq:kkt}.
\end{proof}

We now apply the comparison estimate to establish the last-iterate
residual bound. For a nonempty set $D$, we write
$\operatorname{dist}(v,D)=\inf_{d\in D}\norm{v-d}$.

\begin{corollary}[Last-iterate residuals]\label{cor:rate}
Suppose the assumptions of Theorem~\ref{thm:main} hold.
For any sequence generated by \eqref{eq:admm}, put
$r_{k+1}=Ax^{k+1}+By^{k+1}-c$ and $\Delta y^k=y^{k+1}-y^k$.
Then
\[
 \norm{r_{k+1}}+\norm{B\Delta y^k}=o(k^{-1/2}).
\]
The stationarity residuals satisfy
\[
 \begin{aligned}
 &\norm{\nabla f(x^{k+1})-A^\top\lambda^{k+1}}\\
 &\quad+\operatorname{dist}\bigl(B^\top\lambda^{k+1},\partial g(y^{k+1})\bigr)
 =o(k^{-1/2}).
 \end{aligned}
\]
\end{corollary}
\begin{proof}
Let $\delta_k=\norm{Z^{k+1}-Z^k}$ for $Z^k=(t^k,u^k)$.
The proof of Theorem~\ref{thm:main}(a) gives
$\sum_{k=0}^\infty\delta_k^2<\infty$.
Since the parameters are fixed, the shifted sequence $\{\widetilde Z^k\}$,
defined by $\widetilde Z^k=Z^{k+1}$, is
another trajectory of \eqref{eq:image-iteration}. Apply
\eqref{eq:comparison} to these trajectories with $\ell=j$.
Since $V_i=Z^i-Z^{i+1}$, we have
\[
 \sup_{i\ge j}\delta_i^2\le C\delta_j^2.
\]
In particular, $\delta_k^2\le C\delta_j^2$ whenever $k\ge j$.
Summing over
$j=\lfloor k/2\rfloor,\ldots,k-1$ yields
\[
 \frac{k}{2}\delta_k^2
 \le C\sum_{j=\lfloor k/2\rfloor}^{k-1}\delta_j^2\longrightarrow0 .
\]
The sum tends to zero because $\sum_{j=0}^\infty\delta_j^2<\infty$.
Hence $\delta_k=o(k^{-1/2})$. The identities
$t^{k+1}-t^k=-B\Delta y^k$ and $u^{k+1}-u^k=-\gamma r_{k+1}$ give
\[
 \delta_k^2=\norm{B\Delta y^k}^2+\gamma^2\norm{r_{k+1}}^2.
\]
Since $\gamma>0$ is fixed, the first assertion follows.

The optimality conditions for the two blocks in \eqref{eq:admm}, together
with $\lambda^{k+1}=\lambda^k-\gamma\beta r_{k+1}$, give
\[
 \begin{aligned}
 \nabla f(x^{k+1})-A^\top\lambda^{k+1}
   &=\beta A^\top\bigl((\gamma-1)r_{k+1}+B\Delta y^k\bigr),\\
 B^\top\lambda^{k+1}+\beta(\gamma-1)B^\top r_{k+1}
   &\in\partial g(y^{k+1}).
 \end{aligned}
\]
Thus the second stationarity residual is at most
$\beta|\gamma-1|\norm{B^\top r_{k+1}}$. The first assertion
now gives the stated rate for both residuals.
\end{proof}

\section{Applications and Limitations}\label{sec:applications}

Example~\ref{ex:coupling} illustrates two features common to
quadratic composite problems: a singular quadratic form and a
projection that couples different eigenspaces. We first show that
both primal blocks converge in this example and in other problems
with the identity splitting. We then consider quadratic objectives
that are convex on the affine hull of the feasible set and examine
the case of a linear first objective.

\subsection{Quadratic Losses with a Convex Regularizer or Constraint}

\begin{corollary}\label{cor:identity}
Let $f(x)=\tfrac12x^\top Qx+d^\top x$ with $Q\succeq0$, and let $g$ be
proper, lower semicontinuous, and convex. If $f+g$ attains its minimum,
then for the splitting $x=y$ the sequence
$\{(x^{k+1},y^{k+1},u^{k+1})\}$ generated by
\eqref{eq:admm} converges to a scaled KKT point for every fixed
$\beta>0$ and $\gamma\in(0,2)$ and every initial pair $(y^0,u^0)$.
\end{corollary}
\begin{proof}
At any minimizer $x^\star$ we have $-\nabla f(x^\star)\in\partial g(x^\star)$.
With $A=I$, $B=-I$, and $c=0$, the choices $y^\star=x^\star$ and
$u^\star=\nabla f(x^\star)/\beta$ give \eqref{eq:kkt}. Full column rank
of $B$ gives \eqref{eq:y-attains}. Since $Q+\beta I\succ0$, both
conclusions for the primal blocks in Theorem~\ref{thm:main}(c) apply.
\end{proof}

In \eqref{eq:illustration}, the set of common values $x=y$ at minimizers is
$\{(0,r):r\le0\}$. By Corollary~\ref{cor:identity},
$\{x^{k+1}\}$ and $\{y^{k+1}\}$ converge to the same point in this set.
This holds even though the projection inequality fails on one
eigenspace at the first iteration. The limiting multiplier is zero because
$\nabla f(0,r)=0$ for every $r$. The same corollary applies to
minimization of a convex quadratic over the nonnegative orthant
whenever the minimum is attained, by taking $g=\delta_{\R^{n_1}_+}$.

For example, let $C$ be a nonempty compact convex polytope and
consider
\[
 \min_{x\in C}\ \tfrac12\norm{Dx-b}^2 .
\]
Compactness ensures attainment. Set $g=\delta_C$. Dropping the
constant $\tfrac12\norm{b}^2$ from the least-squares loss gives
$Q=D^\top D$ and $d=-D^\top b$. With $\Pi_C$ denoting Euclidean
projection onto $C$, the primal updates are
\[
 (D^\top D+\beta I)x^{k+1}=D^\top b+\beta(y^k+u^k),\qquad
 y^{k+1}=\Pi_C(x^{k+1}-u^k).
\]
The coefficient matrix is positive definite even when $D$ is rank
deficient. For the LASSO, take $g(y)=\tau\norm{y}_1$ with $\tau>0$.
The second update applies componentwise soft thresholding to
$x^{k+1}-u^k$ with threshold
$\tau/\beta$. The convergence result also applies to group norms
and analysis penalties $g(y)=\tau\norm{Ly}_1$ whenever the
minimum of $f+g$ is attained.

Corollaries~\ref{cor:identity} and~\ref{cor:rate}
give convergence of the primal--dual iterates and a last-iterate
residual bound for these examples throughout $(0,2)$.
For the polytope-constrained least-squares problem and the LASSO
above, the KKT residual mapping of Han, Sun, and Zhang
\cite[Corollary~1, inequality~(37)]{HSZ18} is piecewise polyhedral.
Since $A=I$ and $B=-I$, their positive definiteness conditions hold
with both proximal matrices set to zero. Their estimate then gives a
global $Q$-linear decrease of the weighted distance to the KKT set
for $0<\gamma<\varphi$.

Local convergence rates have also been studied
under additional assumptions. Boley \cite[Theorem~6.4]{Boley2013} established local
linear convergence of classical ADMM for linear and convex quadratic
programs in standard form under strict complementarity and uniqueness of the primal
solution and the inequality multipliers.

\subsection{Quadratic Minimization on the Standard Simplex}

Let $S\in\R^{N\times N}$ be symmetric and let $e$ be the
all-ones vector in $\R^N$. Consider the standard quadratic program
\[
 \min_{p\in\Delta_N} p^\top S p,\qquad
 \Delta_N=\{p\in\R^N:p\ge0,\ e^\top p=1\}.
\]
Only the curvature along the affine hull of $\Delta_N$ matters for
convexity of the restriction. Assume that $z^\top Sz\ge0$ for every
$z\in e^\perp$. To apply Theorem~\ref{thm:main}, we first eliminate
the equality constraint.
Let $p_0=e/N$, and let the columns of $Z$ form an orthonormal
basis of $e^\perp$. Then $p=p_0+Zx$ parametrizes the hyperplane
$e^\top p=1$. Expanding the objective and omitting the constant
$p_0^\top S p_0$ gives \eqref{eq:problem} with
\[
 \begin{gathered}
 Q=2Z^\top S Z,\qquad d=2Z^\top S p_0,\\
 g(y)=\delta_{\Delta_N}(y),\qquad Zx-y=-p_0 .
 \end{gathered}
\]
For every $x$ we have $x^\top Qx=2(Zx)^\top S(Zx)\ge0$, since
$Zx\in e^\perp$. Compactness of $\Delta_N$ guarantees that the quadratic program
has a solution. It also ensures that the second subproblem has a
minimizer for every positive penalty parameter and every center.
Since $p_0\in\operatorname{ri}\Delta_N$, the feasible pair $(0,p_0)$
satisfies the relative interior condition. The subdifferential sum
rule therefore yields a KKT point. Finally, $A=Z$, $B=-I_N$, and
$Q+\beta Z^\top Z=Q+\beta I\succ0$. Theorem~\ref{thm:main} therefore
gives convergence of the sequence
$\{(x^{k+1},y^{k+1},u^{k+1})\}$ to a scaled KKT point for every fixed
$\beta>0$ and $\gamma\in(0,2)$.
The matrix $S$ can be indefinite on $\R^N$. The relevant condition
is $Z^\top SZ\succeq0$.
% Deleted the sentence on the NP-hard instances of Chen and Xia. The
% corresponding uncited bibliography entry has also been removed.

\subsection{Recovering the Estimate for a Linear First Objective}

In the splitting $y=Ax$ with a linear first objective, as in
Gabay and Mercier~\cite{Gab76}, we have $Q=0$, $B=-I$, and $c=0$. Hence $t^k=y^k$ and
$H=A(A^\top A)^\dagger A^\top$.
A singular value decomposition of $A$ shows that $H$ is the orthogonal
projector onto $\operatorname{ran}A$. Thus $\mathcal E_*=\{0\}$, and
the two endpoint identities already yield a one-step estimate.

Fix $\beta>0$, $0<\gamma<2$, and a scaled KKT point
$(x^\star,y^\star,u^\star)$.
Set $D_k=\norm{Y_{1,k}}^2+\gamma^{-1}\norm{U_{0,k}}^2$.
Suppose $g-\tfrac{\sigma}{2}\norm{\cdot}^2$ is convex for some
$\sigma\ge0$.
Since $t^k=y^k$ and $t^\star=y^\star$, we have
$p_k=Y_{k+1}=y^{k+1}-y^\star$. By \eqref{eq:proxopt} and
\eqref{eq:kkt}, we may choose the subgradients
\[
  \begin{aligned}
  \eta^{k+1}&:=\beta(s^{k+1}-u^k-y^{k+1})\in\partial g(y^{k+1}),\\
  \eta^\star&:=-\beta u^\star\in\partial g(y^\star).
  \end{aligned}
\]
Here $s^{k+1}=Ax^{k+1}$. By \eqref{eq:E},
$\eta^{k+1}-\eta^\star=\beta(W_k-p_k)=-\beta v_k$.
Monotonicity of $\partial g-\sigma I$ therefore gives
\[
  -\beta\ip{p_k}{v_k}
  =\ip{p_k}{\eta^{k+1}-\eta^\star}
  \ge \sigma\norm{p_k}^2
  =\sigma\norm{Y_{k+1}}^2.
\]
Since $\mathcal E_*=\{0\}$, adding \eqref{eq:Nident} and
\eqref{eq:zero-mode} gives
\[
  D_k-D_{k+1}
  =(2-\gamma)\norm{Y_{0,k+1}}^2
   +\norm{Y_{1,k+1}-Y_{1,k}}^2-2\ip{p_k}{v_k}.
\]
Substituting the subgradient bound yields
\[
  D_k-D_{k+1}\ge
  \frac{2\sigma}{\beta}\norm{Y_{k+1}}^2
  +(2-\gamma)\norm{Y_{0,k+1}}^2
  +\norm{Y_{1,k+1}-Y_{1,k}}^2.
\]
When $\sigma>0$, the first term controls the full image error.
Even when $\sigma=0$, the last two terms give $Y_{0,k}\to0$
and $Y_{1,k+1}-Y_{1,k}\to0$, hence $y^{k+1}-y^k\to0$.
Under Assumption~\ref{AS1}, Lemma~\ref{lem:bounded} applied to a fixed point gives boundedness of the state sequence. As in the proof of Theorem~\ref{thm:main}(a),
we use the KKT point recovered from a cluster point of $\{(t^k,u^k)\}$
as the reference.
For a quadratic first block with $\mathcal E_*\ne\{0\}$, the
additional term $K(\norm{Y_{*,\ell}}^2+\norm{U_{*,\ell}}^2)$
in \eqref{eq:mainest} tends to zero as $\ell$ ranges along the
subsequence converging to the new reference point.

\subsection{Limitations}

The following example shows why Theorem~\ref{thm:main} distinguishes
convergence of the images from convergence of the primal blocks.

\begin{example}[Convergent images and nonconvergent blocks]\label{ex:free}
Let $A=B=(1,0)$, $c=0$, $Q=0$, $d=0$, and $g=0$, with
$x,y\in\R^2$. Start with $y^0_1=0$ and $u^0=0$.
The updates give $x^{k+1}_1=y^{k+1}_1=u^{k+1}=0$ for all $k$.
Neither subproblem depends on the second coordinate of its block.
Choosing $x^{k+1}_2=y^{k+1}_2=(-1)^k$ therefore gives two
nonconvergent primal sequences $\{x^{k+1}\}$ and $\{y^{k+1}\}$, although both constraint images
and the multiplier remain zero.
\end{example}

Tao and Yuan \cite{TY2018} showed that ADMM can cycle at
$\gamma=2$ for two convex quadratic objectives. The same
phenomenon occurs with a nonsmooth second objective, even
when both subproblems have unique minimizers.

\begin{example}[Cycling at the upper bound]\label{ex:two}
Let $A=1$, $B=-1$, $c=0$, $Q=0$, $d=0$, and $g(y)=|y|$.
For any $\beta>0$, start with $y^0=0$ and $u^0\ne0$.
The first update gives $x^{k+1}=y^k+u^k$. The second minimizes
$|y|+\tfrac{\beta}{2}(y-y^k)^2$, so $y^k=0$ implies $y^{k+1}=0$.
By induction,
\[
 y^{k+1}=0,\qquad x^{k+1}=u^k,\qquad u^{k+1}=(1-\gamma)u^k.
\]
At $\gamma=2$, the sequences $\{x^{k+1}\}$ and $\{u^k\}$ alternate between
$u^0$ and $-u^0$. For $\gamma>2$, the magnitude of the multiplier
grows geometrically.
\end{example}

\section{Conclusion}\label{sec:end}

Although Glowinski's question has been answered negatively for
general convex problems, the full interval $(0,2)$ remains valid
for the convex quadratic composite problems studied here. Under
Assumption~\ref{AS1}, quadraticity of the first objective suffices:
the second may be any proper lower semicontinuous convex function.
For every fixed $\beta>0$ and $\gamma\in(0,2)$, the constraint
images, multipliers, and objective values converge
without rank assumptions on the constraint matrices.
The feasibility and stationarity
residuals at the current iterate are $o(k^{-1/2})$.

The main analytical step is a finite-horizon estimate for the
linear subsystem induced by the quadratic first objective.
It controls all eigenvalues of $H$ throughout $(0,2)$, including
the interior eigenvalues that do not arise in a projector-based
analysis. Summing the scalar estimates before invoking firm
nonexpansiveness accounts for the coupling of the eigenspaces
by the nonlinear second update.
The resulting uniform comparison bound for arbitrary pairs of
trajectories proves both whole-sequence convergence in constraint
space and the last-iterate residual rate.
Example~\ref{ex:two} shows that the upper bound $2$ is sharp for
this problem class: even with unique subproblem minimizers,
the iterates can cycle at $\gamma=2$.

\appendix

\section{Proof of the Scalar Finite-Horizon Estimate}\label{sec:scalar-proof}

We prove Lemma~\ref{lem:finite}. Fix $h\in(0,1)$, $\gamma\in(0,2)$,
and $N\ge1$. Given an input $(q_0,\ldots,q_{N-1})$, let $\xi^{(0)}$
denote the output of \eqref{eq:scalar} for $a_0=b_0=0$.
Linearity allows us to treat the effect of an arbitrary initial state
separately. We write $\rho=1-\gamma h$, so $|\rho|<1$.
The proof has three steps.

\paragraph{Step 1. Representation of the Output for a Zero Initial State.}
Extend the given input by setting $q_j=0$ for $j\ge N$. The first $N$
outputs depend only on $q_0,\ldots,q_{N-1}$, and every subsequent
product $q_j\xi_j^{(0)}$ vanishes. Hence
\[
 \sum_{j=0}^{N-1}q_j\xi_j^{(0)}=\sum_{j=0}^{\infty}q_j\xi_j^{(0)}.
\]
This extension concerns only the finite input in Lemma~\ref{lem:finite}.
No summability of the ADMM sequence is assumed.

Set $q_{-1}=0$. Since $a_j=q_{j-1}$ for $j\ge0$, the second equation
of \eqref{eq:scalar} becomes
\[
 b_{j+1}=\rho b_j+\gamma(q_j-hq_{j-1}).
\]
The right-hand side involves the input and its one-step shift.
We can therefore represent both contributions using a single auxiliary
sequence and its shifts.
Define
\begin{equation}\label{eq:filter}
 z_j=\rho z_{j-1}+q_j,\qquad z_{-1}=z_{-2}=0.
\end{equation}
For $j\ge N$, $z_j=\rho^{j-N+1}z_{N-1}$. Hence
\[
 \sum_{j=N}^\infty |z_j|^2
 =\frac{\rho^2}{1-\rho^2}|z_{N-1}|^2<\infty.
\]
Thus $z=\{z_j\}_{j\ge0}\in\ell^2(\mathbb N_0)$. We claim that
$b_j=\gamma(z_{j-1}-hz_{j-2})$.
The formula holds at $j=0$. Assuming it holds at $j$, we obtain
\[
 b_{j+1}=\gamma\bigl(\rho z_{j-1}+q_j
                      -h(\rho z_{j-2}+q_{j-1})\bigr)
         =\gamma(z_j-hz_{j-1}).
\]
Substituting this expression into the last equation of
\eqref{eq:scalar} and using \eqref{eq:filter} yields
\begin{equation}\label{eq:qv}
\left\{\begin{aligned}
 q_j&=z_j-\rho z_{j-1},\\
 \xi_j^{(0)}&=z_j+(\gamma-1-h)z_{j-1}+h(1-\gamma)z_{j-2}.
\end{aligned}\right.
\end{equation}
Since $q_j=0$ for $j\ge N$, we have $q=\{q_j\}_{j\ge0}\in\ell^2(\mathbb N_0)$.
The two shifted sequences are $(0,z_0,z_1,\ldots)$ and
$(0,0,z_0,z_1,\ldots)$. Inserting leading zeros preserves the sum of
squares, so
\[
 \sum_{j=0}^{\infty}|z_{j-1}|^2
 =\sum_{j=0}^{\infty}|z_{j-2}|^2
 =\sum_{j=0}^{\infty}|z_j|^2.
\]
By \eqref{eq:qv} and the triangle inequality in $\ell^2(\mathbb N_0)$,
\[
 \norm{\xi^{(0)}}_{2}\le
 \bigl(1+|\gamma-1-h|+h|1-\gamma|\bigr)\norm{z}_{2}<\infty.
\]
Thus $\xi^{(0)}=\{\xi_j^{(0)}\}_{j\ge0}\in\ell^2(\mathbb N_0)$.

\paragraph{Step 2. A Lower Bound for the Inner Product.}
In this step we use the inner product and norm of
$\ell^2(\mathbb N_0)$. Let $L$ be the shift $(Lz)_j=z_{j-1}$ with
$z_{-1}=0$. Since inserting an initial zero preserves the norm,
$L$ is an isometry. Write $\eta=\gamma-1-h$ and $\theta=h(1-\gamma)$.
By \eqref{eq:qv},
\[
\begin{aligned}
 \ip{q}{\xi^{(0)}}
 &=\ip{z-\rho Lz}{z+\eta Lz+\theta L^2z}\\
 &=C_0\norm{z}^2+C_1\ip{z}{Lz}+C_2\ip{z}{L^2z},
\end{aligned}
\]
where
\[
 C_0=1-\rho\eta,\qquad
 C_1=\eta-\rho-\rho\theta,\qquad
 C_2=\theta.
\]
We used $\ip{Lz}{L^2z}=\ip{z}{Lz}$, which follows from the isometry of $L$.

The two inner products involving shifts can have either sign.
To obtain a lower bound valid for every input, we use
\[
 \ip{z}{L^2z}=\norm{z}^2-\tfrac12\norm{z-L^2z}^2,\qquad
 \norm{z\pm Lz}^2=2\norm{z}^2\pm2\ip{z}{Lz}.
\]
It follows that
\[
 \ip{q}{\xi^{(0)}}=
 \frac{A_h}{4}\norm{z+Lz}^2
 +\frac{B_h}{4}\norm{z-Lz}^2
 -\frac{C_2}{2}\norm{z-L^2z}^2,
\]
where
$A_h=C_0+C_2+C_1,\;
 B_h=C_0+C_2-C_1$.
Substitution gives
\[
\begin{aligned}
 A_h&=(1-\rho)(1+\eta+\theta)
      =\gamma^2 h(1-h),\\
 B_h&=(1+\rho)(1-\eta+\theta)
      =(2-\gamma h)(1+h)(2-\gamma).
\end{aligned}
\]
Since $-C_2=h(\gamma-1)$, we obtain
\begin{equation}\label{eq:squares}
 {
 \begin{aligned}
 \sum_{j=0}^{\infty}q_j\xi_j^{(0)}
 ={}&\frac{A_h}{4}\norm{z+Lz}^2
      +\frac{B_h}{4}\norm{z-Lz}^2\\
    &+\frac{h(\gamma-1)}{2}\norm{z-L^2z}^2.
 \end{aligned}}
\end{equation}
The first two coefficients are positive for all admissible $h$ and
$\gamma$. The last coefficient changes sign at $\gamma=1$.

For $1\le\gamma<2$, we may drop the last term. Using
$\norm{z+Lz}^2+\norm{z-Lz}^2=4\norm{z}^2$ gives
\begin{equation}\label{eq:positive}
 \sum_{j=0}^{\infty}q_j\xi_j^{(0)}
 \ge\min\{A_h,B_h\}\norm{z}^2.
\end{equation}
For $0<\gamma<1$, the last term in \eqref{eq:squares} is negative
unless $z=L^2z$. We control its magnitude by the squared difference
already present in the second term.
Since $z-L^2z=(z-Lz)+L(z-Lz)$ and $L$ is an isometry,
$\norm{z-L^2z}^2\le4\norm{z-Lz}^2$. Substitution of this bound
and $\norm{z+Lz}^2=4\norm{z}^2-\norm{z-Lz}^2$ gives
\[
 \sum_{j=0}^{\infty}q_j\xi_j^{(0)}
 \ge A_h\norm{z}^2+
 \frac{B_h-A_h-8h(1-\gamma)}4\norm{z-Lz}^2.
\]
The second coefficient is positive because
\[
 B_h-A_h-8h(1-\gamma)
 =2\gamma^2+2(1-\gamma)(1-h)\bigl[2+\gamma(1+h)\bigr]>0.
\]
Thus \eqref{eq:positive} holds in both cases.

Finally, $q=z-\rho Lz$ gives $\norm{q}\le(1+|\rho|)\norm{z}$.
Since $q_j=0$ for $j\ge N$, we conclude that
\begin{equation}\label{eq:zero}
 \sum_{j=0}^{N-1}q_j\xi_j^{(0)}
 \ge\mu_h\sum_{j=0}^{N-1}|q_j|^2,
 \qquad
 \mu_h=\frac{\min\{A_h,B_h\}}{(1+|\rho|)^2}>0.
\end{equation}

\paragraph{Step 3. Dependence on the Initial State.}
For general $(a_0,b_0)$, write
$\xi_j=\xi_j^{(0)}+\xi_j^{\mathrm{free}}$, where
$\xi^{\mathrm{free}}$ is the output for zero input with the given
initial state. We need an estimate of its norm that is uniform in $N$.
With zero input, $a_j=0$ for $j\ge1$, so
\[
 b_1=-\gamma h a_0+\rho b_0,\qquad b_{j+1}=\rho b_j\quad(j\ge1).
\]
Thus the dependence of $b_j$ on $a_0$ for $j\ge1$ enters through
$b_1$. Substituting $b_j=\rho^{j-1}b_1$ into \eqref{eq:scalar} gives
\[
 \begin{aligned}
 \xi_0^{\mathrm{free}}&=-ha_0+(1-h)b_0,\\
 \xi_j^{\mathrm{free}}&=(1-h)\rho^{j-1}(-\gamma h a_0+\rho b_0)
 \quad(j\ge1).
 \end{aligned}
\]
If $\rho=0$, the factor $\rho^{j-1}$ equals $1$ at $j=1$ and
vanishes thereafter. Since $|\rho|<1$, we can sum the geometric
series. We then apply the Cauchy--Schwarz inequality to obtain
\[
 \begin{aligned}
 \sum_{j=0}^{\infty}|\xi_j^{\mathrm{free}}|^2
 &=|-ha_0+(1-h)b_0|^2
 +\frac{(1-h)^2|-\gamma h a_0+\rho b_0|^2}{1-\rho^2}\\
 &\le C_h^2(|a_0|^2+|b_0|^2),\\
 C_h^2&=h^2+(1-h)^2+
 \frac{(1-h)^2(\gamma^2h^2+\rho^2)}{1-\rho^2}.
 \end{aligned}
\]
The constant $C_h$ depends only on $h$ and $\gamma$.

Let $r=(\sum_{j=0}^{N-1}|q_j|^2)^{1/2}$. The Cauchy--Schwarz
inequality gives
\[
 \left|\sum_{j=0}^{N-1}q_j\xi_j^{\mathrm{free}}\right|
 \le r\left(\sum_{j=0}^\infty|\xi_j^{\mathrm{free}}|^2\right)^{1/2}
 \le C_h r\sqrt{|a_0|^2+|b_0|^2}.
\]
Together with \eqref{eq:zero}, this yields
\[
\begin{aligned}
 2\sum_{j=0}^{N-1}q_j\xi_j
 &\ge 2\mu_h r^2-2C_h r\sqrt{|a_0|^2+|b_0|^2}\\
 &\ge\mu_h r^2-\frac{C_h^2}{\mu_h}(|a_0|^2+|b_0|^2),
\end{aligned}
\]
where the last inequality follows by completing the square.
Hence \eqref{eq:scalar_est} holds with $K_h=C_h^2/\mu_h$, which
depends only on $h$ and $\gamma$.\hfill$\square$

\section{Characterizations of Assumption~\ref{AS1}}\label{app:solvability}

\subsection{Existence of a KKT Point}\label{app:kkt-criterion}

The norm of a KKT multiplier bounds the decrease in the objective per
unit of constraint violation.
Burke \cite[Theorem~5.5]{Burke91} related exact penalization by a
distance function to the existence of a Lagrange multiplier for
convex programs. For the equality constraint in \eqref{eq:problem},
the distance of the residual to $\{0\}$ is $\norm{Ax+By-c}$.

\begin{proposition}[Exact penalty characterization]\label{prop:kkt-penalty}
Assumption~\ref{AS1}(i) holds if and only if \eqref{eq:problem} attains
a finite minimum $p^\star$ and there exists a finite $\rho\ge0$ such that
\begin{equation}\label{eq:penalty-criterion}
 f(x)+g(y)\ge p^\star-\rho\norm{Ax+By-c}
 \qquad\text{for all }(x,y)\in\R^{n_1}\times\R^{n_2}.
\end{equation}
The least such $\rho$ equals the minimum norm of an unscaled KKT multiplier.
\end{proposition}
\begin{proof}
Let $(x^\star,y^\star,u^\star)$ satisfy \eqref{eq:kkt} and let
$\lambda^\star=\beta u^\star$. The subgradient inequalities give
\[
 f(x)+g(y)\ge f(x^\star)+g(y^\star)+\ip{\lambda^\star}{Ax+By-c}.
\]
Restricting this inequality to feasible pairs proves that \eqref{eq:problem} attains
a finite minimum $p^\star$.
The Cauchy--Schwarz inequality then gives \eqref{eq:penalty-criterion}
with $\rho=\norm{\lambda^\star}$.

Conversely, let $(x^\star,y^\star)$ be a primal minimizer and suppose
\eqref{eq:penalty-criterion} holds. The penalized objective
$f(x)+g(y)+\rho\norm{Ax+By-c}$ is bounded below by $p^\star$ and
attains this value at $(x^\star,y^\star)$ by feasibility.
Applying the chain and sum rules
(Bertsekas~\cite[Propositions~5.4.5--5.4.6]{Bertsekas2009}) at this pair and
using $\partial\norm{\cdot}(0)=\{w:\norm{w}\le1\}$ gives
\[
 \begin{gathered}
 0=\left(\begin{array}{c}Qx^\star+d\\ s\end{array}\right)
 +\left(\begin{array}{c} A^\top w\\ B^\top w\end{array}\right)
 \text{for some }s\in\partial g(y^\star),\quad \norm{w}\le\rho.
 \end{gathered}
\]
Thus $\lambda^\star=-w$ is a KKT multiplier with
$\norm{\lambda^\star}\le\rho$ and $u^\star=\lambda^\star/\beta$.

For any KKT multiplier $\lambda$, the first inequality of the proof
holds with equality at every primal minimizer. Hence each primal
minimizer minimizes $f(x)+g(y)-\ip{\lambda}{Ax+By-c}$. For any fixed
primal minimizer $(x^\star,y^\star)$, the set of all KKT multipliers is
therefore
\[
 \{\lambda:A^\top\lambda=Qx^\star+d,\ B^\top\lambda\in\partial g(y^\star)\}.
\]
This nonempty closed convex set has a minimum-norm element. The two
implications above identify its norm with the least admissible $\rho$.
\end{proof}

\subsection{Solvability for Every Proximal Center}\label{app:y-criterion}

Set $\psi(v)=g^*(B^\top v)$. The function $\psi$ is lower
semicontinuous and convex. Under Assumption~\ref{AS1}(i), it is proper
because $B^\top\lambda^\star\in\partial g(y^\star)$ implies
$\psi(\lambda^\star)<+\infty$.

\begin{proposition}[Solvability of the second subproblem]\label{prop:attainment-chain}
The following statements are equivalent.
\begin{enumerate}[label=\textup{(\alph*)}]
\item Assumption~\ref{AS1}(ii) holds.
\item For some fixed $\beta>0$, \eqref{eq:y-attains} holds for every $a\in\R^m$.
\item The function $\psi$ is proper and satisfies
\begin{equation}\label{eq:attainment-chain}
 \partial\psi(v)=B\,\partial g^*(B^\top v)
 \qquad\text{for every }v\in\R^m,
\end{equation}
where $B\,\partial g^*(B^\top v)=\{By:y\in\partial g^*(B^\top v)\}$.
\end{enumerate}
\end{proposition}
\begin{proof}
Part~\textup{(a)} implies \textup{(b)}. For any $\beta>0$ and $a\in\R^m$,
the optimality condition for a minimizer $y$ in \eqref{eq:y-attains} is
\begin{equation}\label{eq:y-dual-opt}
 B^\top v\in\partial g(y),\qquad v=\beta(a-By).
\end{equation}
By conjugacy (Bertsekas~\cite[Proposition~5.4.3]{Bertsekas2009}),
the inclusion is equivalent to $y\in\partial g^*(B^\top v)$.
For any $v\in\R^m$ and $y\in\partial g^*(B^\top v)$, the subgradient
inequality for $g^*$ at $B^\top v$, evaluated at $B^\top w$, gives
$\psi(w)\ge\psi(v)+\ip{By}{w-v}$ for all $w$. In particular,
$B\,\partial g^*(B^\top v)\subseteq\partial\psi(v)$.

Suppose \textup{(b)} holds. Any one minimizer gives a point at which
$\psi$ is finite by \eqref{eq:y-dual-opt}. To prove the reverse inclusion,
take $z\in\partial\psi(v)$ and set $a=z+v/\beta$. Choose a minimizer
$y$ for this center and put $w=\beta(a-By)$. Then
$By\in\partial\psi(w)$. Monotonicity of $\partial\psi$ gives
$0\le\ip{v-w}{z-By}=-\beta^{-1}\norm{v-w}^2$.
Consequently $w=v$ and $By=z$, proving \textup{(c)}.

Suppose \textup{(c)} holds. Given any $\beta>0$ and $a\in\R^m$, let
$v$ be the unique minimizer of
$\psi(w)+\frac{1}{2\beta}\norm{w-\beta a}^2$.
This objective is proper, lower semicontinuous, strongly convex, and
coercive, since $\psi$ has an affine minorant. Optimality and
\eqref{eq:attainment-chain} give
$a-v/\beta\in\partial\psi(v)=B\,\partial g^*(B^\top v)$.
We may therefore choose $y\in\partial g^*(B^\top v)$ with
$By=a-v/\beta$. This $y$ satisfies \eqref{eq:y-dual-opt}, proving
\textup{(a)}.
\end{proof}

By the convex chain rule (Bertsekas~\cite[Proposition~5.4.5]{Bertsekas2009}),
$\psi$ is proper and \eqref{eq:attainment-chain} holds if
$
 \operatorname{ran} B^\top\cap
 \operatorname{ri}(\operatorname{dom}g^*)\ne\varnothing.
$
This is the finite-dimensional form of the qualification used by
Brice\~no-Arias and Rold\'an \cite[Proposition~4.2(i)]{BR23} to obtain
solvability for every center in Hilbert spaces.
Full column rank of $B$ guarantees this condition.
If $g$ is polyhedral and Assumption~\ref{AS1}(i) holds, then $g^*$
is polyhedral (Rockafellar~\cite[Theorem~19.2]{Rockafellar70})
and $\psi$ is proper. Hence the polyhedral chain rule
(Bertsekas~\cite[Proposition~5.4.5]{Bertsekas2009})
gives \eqref{eq:attainment-chain}.

\section*{Disclosure on AI Use}
The author used ChatGPT for literature searches, editing, and checking
mathematical arguments. ChatGPT also assisted in developing
Example~\ref{ex:limit-center}.
The author assumes responsibility for all content.

\end{document}